\documentclass[11pt]{article}

\newif\ifshowtodos
\showtodostrue

\usepackage[a4paper,margin=1in]{geometry}
\usepackage{amsmath,amssymb,amsfonts,amsthm,mathtools}
\usepackage{bm}
\IfFileExists{stmaryrd.sty}{\usepackage{stmaryrd}}{%
  \newcommand{\llbracket}{\mathopen{[\![}}%
  \newcommand{\rrbracket}{\mathclose{]\!]}}}
\usepackage{enumitem}
\usepackage{graphicx}
\usepackage{placeins}
\usepackage{xcolor}
\usepackage{booktabs}
\usepackage{hyperref}
\usepackage[nameinlink,capitalize]{cleveref}
\ifshowtodos
  \usepackage{todonotes}
\else
  \usepackage[disable]{todonotes}
\fi
\hypersetup{hidelinks}

\newcommand{\R}{\mathbb{R}}

\newcommand{\Sym}{\mathbb{S}}

\newcommand{\E}{\mathcal{E}}
\newcommand{\V}{\mathcal{V}}
\newcommand{\K}{\mathcal{K}}
\newcommand{\osc}{\operatorname{osc}}
\newcommand{\Div}{\operatorname{Div}}
\newcommand{\diver}{\operatorname{div}}
\newcommand{\dDiv}{\diver\Div}
\newcommand{\rot}{\operatorname{rot}}
\newcommand{\curl}{\operatorname{curl}}
\newcommand{\Grad}{\nabla}
\newcommand{\symgrad}{\varepsilon}
\newcommand{\symcurl}{\operatorname{symcurl}}
\newcommand{\tr}{\operatorname{tr}}

\newcommand{\RT}{\operatorname{RT}}

\newcommand{\dd}{\,\mathrm{d}}
\newcommand{\norm}[1]{\left\lVert #1 \right\rVert}
\newcommand{\seminorm}[1]{\left\lvert #1 \right\rvert}

\newcommand{\inner}[2]{\left(#1 ,\, #2 \right)}
\newcommand{\jump}[1]{\llbracket #1\rrbracket}

\newcommand{\lambdaT}{\lambda_t}
\newcommand{\Th}{\mathcal{T}_h}
\newcommand{\Eh}{\mathcal{E}_h}
\newcommand{\Ehi}{\mathcal{E}_h^i}
\newcommand{\Ehb}{\mathcal{E}_h^\partial}
\newcommand{\Vh}{\mathcal{V}_h}

\newcommand{\Sig}{\Sigma}
\newcommand{\Sigh}{\Sigma_h}
\newcommand{\Qh}{Q_h}

\newif\ifshowchanges
\showchangestrue

\newcommand{\IhV}{\mathcal I_h^V}
\newcommand{\enorm}[1]{%
  \left\lvert\!\left\lvert\!\left\lvert #1
  \right\rvert\!\right\rvert\!\right\rvert_t}

\theoremstyle{plain}
\newtheorem{theorem}{Theorem}[section]
\newtheorem{lemma}[theorem]{Lemma}

\newtheorem*{corollary*}{Corollary}

\theoremstyle{definition}

\newtheorem{remark}[theorem]{Remark}

\numberwithin{equation}{section}

\title{A two-field mixed finite element method for the Reissner--Mindlin plate with a priori and a posteriori error analysis}
\title{A two-field mixed finite element method for the Reissner--Mindlin plate with a priori and a posteriori error analysis}
\author{%
  Rui Ma\thanks{The first author was supported by NSFC project No. 12422114
  and by NSFC project No. 12301466.}
  \quad Qi Sun\\[0.4em]
  \small School of Mathematics and Statistics, Beijing Institute of Technology\\
  \small Beijing 100081, P. R. China\\
  \small \texttt{rui.ma@bit.edu.cn}, \texttt{qisun@bit.edu.cn}%
}
\date{}

\begin{document}
\maketitle

\begin{abstract}
This paper develops and analyzes a two-field mixed finite element method for
the Reissner--Mindlin plate with the bending moment and transverse deflection
as unknowns. Eliminating the shear force and rotation from the four-field
system yields a formulation directly in terms of these two fields, where the
bending moment lies in $H(\Div;\Sym)\cap H(\diver\Div;\Sym)$ and satisfies the
prescribed moment and shear boundary conditions. For polynomial degree
$k\ge3$, the moment is discretized by the conforming element of
\cite{HuMaZhang2021} and the deflection by discontinuous piecewise polynomials
of degree $k-2$; the resulting scheme is uniformly stable and equivalent to
the associated Hu--Zhang/BDM four-field method. Direct a priori analysis on
the two-field formulation establishes thickness-independent error bounds under
mixed homogeneous hard-clamped, hard simply supported, and free boundary
conditions. On convex polygons with homogeneous hard-clamped boundaries,
optimal $O(h^{k+1})$ $L^2$ convergence holds for smooth moments, and
first-order bounds in both the thickness-weighted and $L^2$ norms hold for
any load in $L^2(\Omega)$. For mixed boundary conditions, a
thickness-robust residual a posteriori estimator is proved to be reliable and
globally efficient up to data oscillation.  Numerical experiments confirm
the convergence rates and the effectiveness of the estimator.
\end{abstract}

\section{Introduction}

The Reissner--Mindlin model describes transverse plate bending while retaining
transverse shear deformation.  Its primary unknowns are the transverse
deflection $w$ and the rotation $\phi$ \cite{Reissner1945,Mindlin1951}. 
In the usual nondimensional scaling, the coefficient of the shear energy
is proportional to the inverse square of the plate thickness $t$.
In the limit $t\to0$, the Kirchhoff--Love constraint
$\phi=\Grad w$ is recovered.
Standard low-order conforming finite elements may fail
to enforce this constraint uniformly and consequently suffer from shear
locking \cite{ArnoldFalk1989}.
Methods designed to avoid shear locking include
reduced-integration schemes and methods based on mixed
interpolation of tensorial components (MITC)
\cite{BatheDvorkin1985,BrezziBatheFortin1989,BrezziFortinStenberg1991},
mixed finite element methods
\cite{BrezziFortin1986,HughesFranca1988,DuranLiberman1992}, and
a uniformly accurate nonconforming method \cite{ArnoldFalk1989}.
Recent work extends locking-free discretizations to
polygonal meshes \cite{DiPietroDroniou2022} and examines the interplay
between domain topology and mixed boundary conditions
\cite{AinsworthParker2025}. Two-field formulations in terms of the
deflection and shear strain have been discretized by isogeometric
\cite{BeiraoEtAl2015ShearDeflection} and virtual element
\cite{BeiraoMoraRivera2019} methods.

Several mixed formulations introduce the bending moment $\sigma$ as an independent unknown alongside the
rotation $\phi$ and the deflection $w$. The first-order mixed method in
\cite{BehrensGuzman2011Mindlin} imposes moment symmetry weakly and
introduces the deflection gradient and the skew-symmetric part of the
rotation gradient as additional unknowns. The formulation in \cite{BeiraoMoraRodriguez2013}
retains the shear force and enforces moment symmetry weakly by means
of a multiplier. 
The TDNNS method in \cite{PechsteinSchoeberl2017} uses bending moments
with continuous normal--normal components and rotations with continuous
tangential components.
The three-field methods in \cite{SkyEtAl2023,HuYang2025}
enforce symmetry strongly by using the $H(\Div)$-conforming Hu--Zhang
elements of degree $k$ \cite{HuZhang2015} for the bending moment.
They pair these elements with discontinuous $P_{k-1}$ rotations and
continuous $P_k$ deflections.
The four-field method in \cite{SkyEtAl2023} uses the same moment
elements and approximates the shear force independently with
Raviart--Thomas elements. Brezzi--Douglas--Marini
(BDM) elements are also proposed for the shear force
\cite[Remark~3.1]{SkyEtAl2023}. The analysis in
\cite{HuYang2025} establishes discrete well-posedness and a priori
error estimates for two families of three-field
discretizations. Discontinuous Petrov--Galerkin methods based on an
ultraweak formulation and on a decomposition of the shear force are
studied in \cite{FuehrerHeuerSayas2020} and
\cite{FuehrerHeuerNiemi2023}, respectively.

Residual a posteriori estimates for plate bending
include those for mixed, nonconforming, linked-interpolation, and MITC methods
\cite{Liberman2001,CarstensenWeinberg2001,Carstensen2002,LovadinaStenberg2005,
CarstensenSchoeberl2006,CarstensenHu2008,HuHuang2010}.
For a low-order quadrilateral hybrid element, both the a priori error
bound and the reliability estimate for a residual estimator are uniform
in the plate thickness \cite{CarstensenXieYuZhou2011}.
Robust equilibrated estimates are established in \cite{CreuseNicaiseVerhille2011}.
For a formulation in terms of the rotation and a scalar shear potential,
a thickness-robust residual estimator is derived in
\cite{GallistlSchedensack2025}, where its extension to mixed boundary
conditions is also discussed. 

While the strongly symmetric formulations in \cite{SkyEtAl2023,HuYang2025}
retain three or four independent fields, this paper eliminates both the
rotation and the shear force to obtain a two-field formulation and carries
out the stability and error analysis directly on this two-field system,
yielding thickness-independent bounds under mixed boundary conditions.
The two-field formulation proposed in this paper retains the bending
moment $\sigma$ and the transverse deflection $w$ as independent unknowns.
The equilibrium equation $q=\Div\sigma$ eliminates the shear force
from the four-field formulation. Taking the divergence of the moment
test function as the shear test function then eliminates the rotation.
The moment space
thus consists of tensors in $H(\Div;\Sym)\cap H(\dDiv;\Sym)$ satisfying
the prescribed moment and shear boundary conditions.
This paper develops and analyzes a two-field mixed finite element
method based on the above formulation.
For $k\ge3$, the bending moment is approximated by the degree-$k$
$H(\Div;\Sym)\cap H(\dDiv;\Sym)$-conforming element in
\cite{HuMaZhang2021} and the transverse deflection by discontinuous
piecewise polynomials of degree $k-2$.
The proposed two-field method is equivalent to the four-field
method that uses the degree-$k$ $H(\Div;\Sym)$-conforming Hu-Zhang element
in \cite{HuZhang2015} for the bending moment and the BDM element
of degree $k-1$ for the shear force.
In particular, the shear force can be recovered directly as
$q_h=\Div\sigma_h$.  

The a priori error analysis is carried out in a thickness-weighted
lower-order norm combining the $L^2$ error in $\sigma$ and the
thickness-weighted $L^2$ error in $\Div\sigma$. 
For smooth solutions under mixed homogeneous hard-clamped (HC)/hard simply supported (HSS)/free (F) boundary
conditions, a commuting quasi-interpolant for the bending moment
yields the bound $C(h^{k+1}+t h^k)\seminorm{\sigma}_{k+1}$ in this norm, with $C$
independent of $t$.
On convex polygons with homogeneous HC conditions on the entire
boundary, two further results are established with constants
independent of $t$.
\begin{itemize}
\item For $\sigma\in H^{k+1}(\Omega;\Sym)$, the optimal $L^2$ error
estimate
$\norm{\sigma-\sigma_h}_0\le Ch^{k+1}\seminorm{\sigma}_{k+1}$
is established. The key ingredient is a discrete duality argument
combined with the elementwise zero-mean property of the divergence
of the moment interpolation error, which yields an extra factor
of $h$ in the estimate of the shear term.

\item Since $\seminorm{\sigma}_{k+1}$ may become unbounded as
$t\to0$, a commuting interpolant for moments of limited regularity
is constructed to derive uniform first-order error bounds in both
the thickness-weighted and $L^2$ norms for any 
load in $L^2$.
\end{itemize}

For mixed HC/HSS/F boundary conditions on a simply connected polygon, a
residual-based a posteriori error estimator is derived under the assumptions
that the mesh resolves the boundary partition and that the free boundary is
empty or connected. The estimator is proved to be reliable and globally
efficient up to data oscillation, with constants independent of the plate
thickness $t$. In the reliability proof, a boundary-preserving commuting
interpolation yields an elementwise zero-mean divergence error, allowing the
potential error to be decomposed into local divergence liftings and the curl
of an $H^2$ scalar potential. The former are controlled by the element
residuals and the jumps in the tangential component of the discrete shear
force, while the latter is bounded using the residuals of
\cite{ChenHuHuangMan2018}. Besides, for homogeneous boundary data, the residual and data
oscillation terms of the estimator extend continuously to $t=0$ and
coincide with those of the Kirchhoff--Love plate estimator in
\cite{HuMaZhangAdaptive}. 
Global efficiency follows from piecewise polynomial test functions and a
thickness-dependent edge lifting supported in strips of width
comparable to $\min\{h_e,\sqrt{\lambdaT}\}$.

The rest of the paper is organized as follows.
Section~\ref{sec:model} derives the two-field formulation and proves
its uniform well-posedness and
equivalence to the four-field formulation.
Section~\ref{sec:discrete} presents the discretization and the a priori
analysis, including the low-regularity and optimal
$L^2$ error estimates.
Section~\ref{sec:aposteriori} introduces the residual
estimator and proves its reliability and efficiency.
Section~\ref{sec:numerics} reports numerical results on
uniform and adaptive meshes. It also compares strong
enforcement of the zero twisting moment condition on free edges with
weak enforcement by Nitsche's method in the thin-plate regime.
\section{\texorpdfstring{Preliminaries and variational formulations}{Preliminaries and variational formulations}}\label{sec:model}

This section introduces the notation, the Reissner--Mindlin plate model,
and the boundary conditions. A two-field formulation is proposed, and
its well-posedness and equivalence to the four-field formulation are
established. For simplicity, the analysis is restricted to HC/HSS/F
boundary conditions.
\subsection{Notation}
Let $\Omega\subset\R^2$ be a bounded, simply connected Lipschitz polygon with
boundary $\partial\Omega$.  A point in $\Omega$ is denoted by
$x=(x_1,x_2)$.  The unit outward normal vector is denoted by
$n=(n_1,n_2)^T$, and $s=(-n_2,n_1)^T$ denotes the associated unit tangential vector.
Let $\Sym:=\{\tau\in\R^{2\times2}:\tau^T=\tau\}$ denote the
space of real symmetric matrices.
For a measurable set $G\subset\overline\Omega$, $(\cdot,\cdot)_G$ and
$\norm{\cdot}_{0,G}$ denote the $L^2$ inner product and norm over $G$, respectively;
the subscript is omitted when $G=\Omega$.  The Sobolev norm and seminorm on
$H^m(G;X)$ are denoted by $\norm{\cdot}_{m,G}$ and $\seminorm{\cdot}_{m,G}$.   Let $P_j(G;X)$ denote the space of polynomials of total
degree at most $j$ on $G$, taking values in the space $X$. The range space $X$ is one of $\R$, $\R^2$, and $\Sym$,
and is omitted in the scalar case. For $j<0$, set $P_j(G;X)=\{0\}$.

Let $\Th$ be a shape-regular triangulation of $\Omega$ into triangles.  The sets of all vertices,
edges, interior edges, and boundary edges of $\Th$ are denoted by $\Vh$, $\Eh$, $\Ehi$,
and $\Ehb$, respectively.  For $K\in\Th$ and $e\in\Eh$, let
$h_K:=|K|^{1/2}$, $h_e:=|e|$, and $h:=\max_{K\in\Th}h_K$.
The sets of vertices and edges of $K$ are denoted by $\V(K)$ and $\E(K)$,
respectively. Write $x^\perp=(x_2,-x_1)^T$ and let $\widetilde P_m(K)$
denote the homogeneous polynomials of degree $m$. The lowest-order
Raviart--Thomas space on $\Omega$ and the rotated Raviart--Thomas
spaces on $K$ are denoted by
\[
 \RT:=\{a+b x:a\in\R^2,\ b\in\R\},\qquad
 \RT_m^\perp(K):=P_m(K;\R^2)\oplus x^\perp\widetilde P_m(K)
 \quad(m\ge0).
\]
Set $\RT_m^\perp(K)=\{0\}$ for $m<0$. In particular,
$\RT_0^\perp(K)=\{a+b x^\perp:a\in\R^2,\ b\in\R\}$ is the space of
rigid motions on $K$.

On each triangle $K$, let $\lambda_i$, $i=1,2,3$, denote the barycentric coordinates.  
Given an edge \(e\in\mathcal{E}_h\), let \(n_e=(n_1,n_2)^{\mathrm T}\) and \(s_e=(-n_2,n_1)^{\mathrm T}\) denote a unit normal vector and the corresponding unit tangential vector to \(e\), respectively. For a boundary edge \(e\subset\partial\Omega\), \(n_e\) is chosen as the outward unit normal vector \(n\).  If $e=K^+\cap K^-$ is an interior
edge, the jump of a piecewise smooth function is
$\jump{v}:=v|_{K^+}-v|_{K^-}$ with the fixed orientation; on a boundary edge,
$\jump{v}$ denotes the trace.  For $G\in\Th\cup\Eh$, $\omega(G)$ denotes
the union of all elements sharing at least one vertex with $G$.  
For $\mathcal G\subseteq\Th$ or $\mathcal G\subseteq\Eh$,
define the piecewise polynomial space
\[
 \mathcal P_j(\mathcal G;X)
 :=\{v\in L^2(\cup_{G\in\mathcal G}G;X):
             v|_G\in P_j(G;X)  \text{ for all } G\in\mathcal G\}.
\]

For $v:\Omega\to\R^2$, $q:\Omega\to\R^2$, and
$\tau:\Omega\to\Sym$, define
\[
 \symgrad(v):=\frac12(\Grad v+\Grad v^T),\qquad
 \diver q:=\partial_{x_1}q_1+\partial_{x_2}q_2,
\]
\[
 \Div\tau:=
 \begin{pmatrix}
  \partial_{x_1}\tau_{11}+\partial_{x_2}\tau_{12}\\
  \partial_{x_1}\tau_{21}+\partial_{x_2}\tau_{22}
 \end{pmatrix},
 \qquad
 \diver\Div\tau:=\diver(\Div\tau).
\]
Define
\[
\begin{aligned}
 H(\diver,\Omega;\R^2)
 &:=\{q\in L^2(\Omega;\R^2):\diver q\in L^2(\Omega)\},\\
 H(\Div,\Omega;\Sym)
 &:=\{\tau\in L^2(\Omega;\Sym):\Div\tau\in L^2(\Omega;\R^2)\},\\
 H(\diver\Div,\Omega;\Sym)
 &:=\{\tau\in L^2(\Omega;\Sym):\diver\Div\tau\in L^2(\Omega)\},\\
 H^1(\diver,\Omega;\R^2)
 &:=\{v\in H^1(\Omega;\R^2):\diver v\in H^1(\Omega)\}.
\end{aligned}
\]
All differential operators are understood in the distributional sense.
Throughout the paper, $X\lesssim Y$ means $X\le CY$ with a constant $C$
independent of the mesh size.  Dependence on the plate thickness is stated
explicitly whenever relevant.

For a scalar function $\zeta$, define the two-dimensional curl operator by
\[
 \curl\zeta:=(\partial_{x_2}\zeta,-\partial_{x_1}\zeta)^T.
\]
For $\varphi=(\varphi_1,\varphi_2)^T$, define the symmetric curl operator by
\[
 \symcurl\varphi:=
 \begin{pmatrix}
  \partial_{x_2}\varphi_1 &
  \dfrac{\partial_{x_2}\varphi_2-\partial_{x_1}\varphi_1}{2}\\[0.5em]
  \dfrac{\partial_{x_2}\varphi_2-\partial_{x_1}\varphi_1}{2} &
  -\partial_{x_1}\varphi_2
 \end{pmatrix}.
\]
For a vector field $v$ and a matrix field $\tau$, define
\[
 \rot v:=\partial_{x_1}v_2-\partial_{x_2}v_1,\qquad
 \rot\tau:=
 \begin{pmatrix}
  \partial_{x_1}\tau_{12}-\partial_{x_2}\tau_{11}\\
  \partial_{x_1}\tau_{22}-\partial_{x_2}\tau_{21}
 \end{pmatrix}.
\]
The kernel of $\symcurl$ on $H^1(\Omega;\R^2)$ is $\RT$. Direct
differentiation gives
\begin{equation}\label{eq:div-symcurl}
 \Div(\symcurl\varphi)=\tfrac12\curl(\diver\varphi),
 \qquad
 \diver\Div(\symcurl\varphi)=0.
\end{equation}
On a straight edge with normal $n$ and tangent $s$, the following identities hold
(see also \cite[Lemma~2.1]{HuMaZhangAdaptive})
\begin{align}\label{eq:edge-symcurl}
\begin{aligned}
&n^T(\symcurl\varphi)n=\partial_s(\varphi\cdot n),\quad
 s^T(\symcurl\varphi)n
 =\partial_s(\varphi\cdot s)-\frac12\diver\varphi,
\\
&n^T\Div(\symcurl\varphi)=\frac12\partial_s(\diver\varphi).
\end{aligned}
\end{align}

\subsection{The Reissner--Mindlin plate model and boundary conditions}
Let $w:\Omega\to\R$ denote the transverse deflection and
$\phi:\Omega\to\R^2$ the rotation.  The bending and transverse shear strains
are $\symgrad(\phi)$ and $\Grad w-\phi$, respectively.  The bending compliance
operator $A:\Sym\to\Sym$ is defined by
 \begin{equation*}
 A\tau
 =\frac{1}{D(1-\nu)}
 \left(\tau-\frac{\nu}{1+\nu}\tr(\tau)I\right),
 \qquad \tau\in\Sym,
\end{equation*} 
with inverse
\begin{equation*}
 A^{-1}\kappa
 =D\left((1-\nu)\kappa+\nu\tr(\kappa)I\right).
\end{equation*}
Here $D>0$ is the bending stiffness and $\nu$ is the
Poisson ratio, assumed to lie in the physical range $-1<\nu<1/2$ for an
isotropic material. In this range, $A$ is a symmetric positive-definite
isomorphism on $\Sym$.
The scaled shear parameter is
$
 \lambdaT:=\frac{t^2}{k_s\mu},
$
where $t>0$ is the plate thickness, $k_s$ is the shear correction factor, and
$\mu$ is the shear modulus.

For a transverse load $g\in L^2(\Omega)$, the Reissner--Mindlin equations read
\begin{equation}\label{eq:primal-strong}
\begin{aligned}
 -\lambdaT^{-1}\diver(\Grad w-\phi)&=g,\\
 -\Div\bigl(A^{-1}\symgrad(\phi)\bigr)
 -\lambdaT^{-1}(\Grad w-\phi)&=0
 \qquad\text{in }\Omega.
\end{aligned}
\end{equation}
Introduce the bending moment $\sigma:=A^{-1}\symgrad(\phi)$ and the shear force $q:=\lambdaT^{-1}(\phi-\Grad w)$.
Then \eqref{eq:primal-strong} can be written as the first-order
system \cite{BehrensGuzman2011Mindlin}
\begin{equation}\label{eq:first-order-system}
\begin{aligned}
 A\sigma-\symgrad(\phi)&=0,
 &\qquad
 \lambdaT q+\Grad w-\phi&=0,\\
 \Div\sigma-q&=0,
 &
 \diver q&=g.
\end{aligned}
\end{equation}

Set $\sigma_{nn}:=n^T\sigma n$, $\sigma_{sn}:=s^T\sigma n$,
and $q_n:=q\cdot n$.
Following \cite{ArnoldFalk1996}, the five standard  boundary conditions can be written as
\begin{align*}
 \mathrm{HC}\ \text{(hard clamped)}:\quad
 &w=0,\qquad \phi\cdot n=0,\qquad \phi\cdot s=0,\\
 \mathrm{SC}\ \text{(soft clamped)}:\quad
 &w=0,\qquad \phi\cdot n=0,\qquad \sigma_{sn}=0,\\
 \mathrm{HSS}\ \text{(hard simply supported)}:\quad
 &w=0,\qquad \sigma_{nn}=0,\qquad \phi\cdot s=0,\\
 \mathrm{SSS}\ \text{(soft simply supported)}:\quad
 &w=0,\qquad \sigma_{nn}=0,\qquad \sigma_{sn}=0,\\
 \mathrm{F}\ \text{(free)}:\quad
 &q_n=0,\qquad \sigma_{nn}=0,\qquad \sigma_{sn}=0.
\end{align*}

Consider the HC/HSS/F boundary partition
\[
 \partial\Omega
 =\overline{\Gamma_{HC}}\cup\overline{\Gamma_{HSS}}\cup\overline{\Gamma_F},
\]
with pairwise disjoint relative interiors and $|\Gamma_{HC}|>0$. On
$\Gamma_{HC}$ both $w$ and $\phi$ vanish. On $\Gamma_{HSS}$ the conditions
are $w=0$, $\phi\cdot s=0$, and $\sigma_{nn}=0$. On $\Gamma_F$, the
conditions are $\sigma n=0$ and $q\cdot n=0$. Each boundary edge of
$\Th$ lies in the closure of one of the three boundary portions.
In Section~\ref{sec:aposteriori}, $\Gamma_F$ is assumed to be empty or
connected.

\subsection{Mixed variational formulations}\label{sec:robust-formulation}

For the mixed HC/HSS/F boundary partition, define the following two
spaces by
\[
\begin{aligned}
 X &:= \bigl\{\tau\in H(\Div,\Omega;\Sym):
      \tau_{nn}=0 \text{ on }\Gamma_{HSS},\
      \tau n=0 \text{ on }\Gamma_F\bigr\},\\
 Y &:= \bigl\{p\in H(\diver,\Omega;\R^2):
      p\cdot n=0 \text{ on }\Gamma_F\bigr\}.
\end{aligned}
\]
The four-field mixed formulation of
\eqref{eq:first-order-system} seeks $(\sigma,q)\in X\times Y$ and
$(w,\phi)\in L^2(\Omega)\times L^2(\Omega;\R^2)$ such that
\begin{equation}\label{eq:unified-four-field}
\begin{aligned}
 (A\sigma,\tau)+\lambdaT(q,p)+(\Div\tau-p,\phi)-(\diver p,w)
 &=0,\\
 (\Div\sigma-q,\psi)-(\diver q,v)&=-(g,v)
\end{aligned}
\end{equation}
for all $(\tau,p)\in X\times Y$ and
$(v,\psi)\in L^2(\Omega)\times L^2(\Omega;\R^2)$.
For a fully hard-clamped plate, this formulation is given in
\cite[Theorem~2.2]{SkyEtAl2023}.

Taking $v=0$ and $\psi=0$ in turn in the second equation yields
$q=\Div\sigma$ and $\diver q=g$. Since $\sigma\in X$ and $q\in Y$,
the bending moment therefore belongs to
\begin{align}\label{eq:SigmaBoundary}
\begin{aligned}
 \Sig:= \{ &\tau\in H(\Div,\Omega;\Sym)\cap H(\dDiv,\Omega;\Sym), \\
 &\tau_{nn}=0 \text{ on }\Gamma_{HSS},\quad
   \tau n=0,\quad \Div\tau\cdot n=0 \text{ on }\Gamma_F \}.
 \end{aligned}
\end{align}
Equip $\Sig$ with the norm
\begin{equation}\label{eq:Sigma-norm}
 \norm{\tau}_{\Sig,t}^2
 :=(A\tau,\tau)+\lambdaT\norm{\Div\tau}_0^2+\norm{\dDiv\tau}_0^2.
\end{equation}

For each $\tau\in\Sig$, taking $p=\Div\tau\in Y$ in the first equation of
\eqref{eq:unified-four-field} eliminates the rotation $\phi$.
Substitution of $q=\Div\sigma$ then leads to the two-field formulation:
find $(\sigma,w)\in\Sig\times L^2(\Omega)$ such that
\begin{equation}\label{eq:continuous-two-field}
\begin{aligned}
 a_t(\sigma,\tau)+b(\tau,w)&=0
 &&\text{for all }\tau\in\Sig,\\
 b(\sigma,v)&=-(g,v)
 &&\text{for all }v\in L^2(\Omega),
\end{aligned}
\end{equation}
where
\[
 a_t(\sigma,\tau):=(A\sigma,\tau)+\lambdaT(\Div\sigma,\Div\tau),
 \qquad
 b(\tau,v):=-(\dDiv\tau,v).
\]
The bilinear form $a_t(\cdot,\cdot)$ induces the lower-order norm
\begin{equation}\label{eq:at-norm}
 \enorm{\tau}^2
 :=a_t(\tau,\tau)
 =(A\tau,\tau)+\lambdaT\norm{\Div\tau}_0^2.
\end{equation}

\begin{remark}[Other boundary conditions]\label{rem:other-homogeneous-bc}
On an SC portion each test function $\tau\in\Sig$ satisfies $\tau_{sn}=0$,
and on an SSS portion it satisfies $\tau n=0$.
For a purely free plate, the rigid-motion kernel must be removed. Equivalently,
the deflection space in the two-field formulation can be taken as
$P_1(\Omega)^\perp$, under the compatibility condition
$(g,p)=0$ for all $p\in P_1(\Omega)$.
\end{remark}

\begin{remark}[Kirchhoff--Love limit]\label{rem:kirchhoff-limit}
Since $\lambdaT=O(t^2)$, the shear constraint   implies 
$\phi_t\to\Grad w_0$ as $t\to0$.  Accordingly, the limiting bending moment
satisfies
\[
 \sigma_0=A^{-1}\Grad^2w_0,
 \qquad
 \diver\Div\sigma_0=g,
\]
which is the Kirchhoff--Love plate equation. The shear term in
\eqref{eq:continuous-two-field} vanishes in the limit. The limiting moment
belongs to $H(\diver\Div,\Omega;\Sym)$ with the corresponding boundary
conditions. A free boundary may give rise to
a boundary layer as $t\to0$ \cite{ArnoldFalk,ArnoldFalk1996,BeiraoBrezziFree2004}.
\end{remark}

\subsection{\texorpdfstring{Well-posedness of \eqref{eq:continuous-two-field} and equivalence to the four-field formulation}{Well-posedness and equivalence to the four-field formulation}}\label{sec:continuous}

\begin{theorem}\label{thm:continuous-wellposed}
Let $0<t\le t_0$ and $g\in L^2(\Omega)$. For the mixed boundary partition
with $|\Gamma_{HC}|>0$, the two-field formulation
\eqref{eq:continuous-two-field} admits a
unique solution $(\sigma,w)\in\Sig\times L^2(\Omega)$ satisfying
\begin{equation}\label{eq:continuous-stability}
 \norm{\sigma}_{\Sig,t}+\norm{w}_0\lesssim\norm{g}_0.
\end{equation}
The hidden constant is independent of $t$ for $0<t\le t_0$.
\end{theorem}
\begin{proof}
The forms $a_t$ and $b$ are continuous with respect to
$\norm{\tau}_{\Sig,t}$ and $\norm{v}_0$. 
On the kernel of $b$, $\dDiv\tau=0$ and hence
$a_t(\tau,\tau)=\norm{\tau}_{\Sig,t}^2$.

Given $v\in L^2(\Omega)$, the construction in
\cite[Appendix~A, proof of Theorem~3.1]{HuMaZhangAdaptive} provides
$p\in H^1(\Omega;\R^2)$ with $\diver p=v$, $p\cdot n=0$ on $\Gamma_F$,
and $\norm{p}_1\lesssim\norm{v}_0$.
By \cite[Lemma~A.1]{HuMaZhangAdaptive}, there exists a tensor
$\tau\in H^1(\Omega;\Sym)$ with $\Div\tau=p$,
$\tau_{nn}=0$ on $\Gamma_{HSS}$, $\tau n=0$ on $\Gamma_F$, and
$\norm{\tau}_1\lesssim\norm{p}_0$. Hence $\tau\in\Sig$ and
\begin{equation*}
 \dDiv\tau=v,\qquad
 \norm{\tau}_1+\norm{\Div\tau}_1\lesssim\norm{v}_0.
\end{equation*}
In particular, $\norm{\tau}_{\Sig,t}\lesssim\norm{v}_0$ uniformly for
$0<t\le t_0$, which proves
\begin{equation}\label{eq:continuous-infsup}
 \sup_{0\ne\tau\in\Sig}
 \frac{(\dDiv\tau,v)}{\norm{\tau}_{\Sig,t}}
 \gtrsim\norm{v}_0\qquad\forall v\in L^2(\Omega).
\end{equation}
The Babu\v{s}ka--Brezzi theory \cite{BoffiBrezziFortin} leads to the  well-posedness  of \eqref{eq:continuous-two-field} and 
\eqref{eq:continuous-stability}.
\end{proof}

\begin{remark}[Equivalence to \eqref{eq:unified-four-field}]\label{thm:continuous-equivalence}
If $(\sigma,q,w,\phi)$ solves the four-field formulation
\eqref{eq:unified-four-field}, then by the argument in
Section~\ref{sec:robust-formulation}, $(\sigma,w)$ solves the two-field formulation
\eqref{eq:continuous-two-field}. Conversely, if $(\sigma,w)$ solves the formulation \eqref{eq:continuous-two-field}, set $q=\Div\sigma$. Since $|\Gamma_{HC}|>0$, the divergence operator
$\Div:X\to L^2(\Omega;\R^2)$ admits a bounded right inverse
by \cite[Theorem~2.2]{AznaranHuParker}.
Since $\ker(\Div|_X)\subset\Sig$, the first two-field equation implies
$(A\sigma,\tau)=0$ on this kernel. The bounded right inverse therefore makes
$r\mapsto -(A\sigma,\tau)$, where $\Div\tau=r$, a well-defined bounded
functional on $L^2(\Omega;\R^2)$. Its Riesz representative $\phi$ satisfies
$(\phi,\Div\tau)=-(A\sigma,\tau)$ for every $\tau\in X$.
For any $p\in Y$, choose $\tau\in X$
with $\Div\tau=p$. Then $\tau\in\Sig$ by definition.
The first two-field equation yields
$\lambdaT(q,p)-(\phi,p)-(w,\diver p)=0$.
Together with $\diver q=g$, these identities establish
\eqref{eq:unified-four-field} and determine the four-field extension uniquely.
Moreover, under homogeneous HC boundary conditions, Theorem~\ref{thm:continuous-wellposed}
can be derived by the above equivalence and the four-field well-posedness
result of \cite[Theorem~2.2]{SkyEtAl2023} as well.
\end{remark}

\section{\texorpdfstring{Mixed finite element method and a priori error analysis}{Mixed finite element method and a priori error analysis}}\label{sec:discrete}

Throughout this section, $0<t\le t_0$. A two-field mixed finite element
method for \eqref{eq:continuous-two-field} is presented and shown to be
equivalent to the Hu--Zhang/BDM four-field mixed finite element method. For smooth solutions, error estimates are derived for the pair
$(\sigma,w)$ in the product norm on $\Sig\times L^2(\Omega)$ and for
the bending moment $\sigma$ measured in $\enorm{\cdot}$.
An $L^2$ error estimate for $\sigma$ is also established on convex
polygons with fully hard-clamped boundary conditions. 
Under the same domain and boundary assumptions, if the load $g$ is only
assumed to belong to $L^2(\Omega)$, error estimates for $\sigma$ in $\enorm{\cdot}$ and $L^2$ are obtained in terms of $g$ alone.

\subsection{Finite element spaces and the discrete problem}
\label{sec:finite-element-spaces}
Let \(k\ge 3\), and define
\[
\mathcal Jq:=
\begin{pmatrix}
 \partial_{x_2x_2}q & -\partial_{x_1x_2}q\\
 -\partial_{x_1x_2}q & \partial_{x_1x_1}q
\end{pmatrix}.
\]
The bending moment \(\sigma\) is discretized by using the
\(H(\diver\Div,\Omega;\mathbb S)\cap H(\Div,\Omega;\mathbb S)\)-conforming
finite element of \cite{HuMaZhang2021}. For each \(K\in\Th\) and $\tau\in P_k(K;\mathbb{S})$, the
degrees of freedom read
\begin{align}
 \tau(a)
 &\quad \text{for all } a\in\V(K),                                           \label{dof:moment-vertex}\\
 \inner{\tau n_e}{r}_e
 &\quad \text{for all } r\in P_{k-2}(e;\R^2),\; e\in\E(K),                \label{dof:moment-normal}\\
 \inner{n_e^T\Div\tau}{q}_e
 &\quad \text{for all } q\in P_{k-1}(e),\; e\in\E(K),                     \label{dof:moment-divnormal}\\
 \inner{\tau}{\Grad^2q}_K
 &\quad \text{for all } q\in P_{k-2}(K),                                    \label{dof:moment-hessian}\\
 \inner{\tau}{\Grad\curl q}_K
 &\quad \text{for all } q\in
 \lambda_1\lambda_2\lambda_3 P_{k-3}(K),\; \int_Kq \mathrm{dx}=0,          \label{dof:moment-gradcurl}\\
 \inner{\tau}{\mathcal Jq}_K
 &\quad\text{for all }  q\in \lambda_1^2\lambda_2^2\lambda_3^2P_{k-4}(K).                               \label{dof:moment-airy}
\end{align}
The conforming finite element space for the bending moment reads
\begin{equation}\label{eq:Sigma-h-defined}
 \Sigh:=\bigl\{\tau\in\Sig:
   \tau|_K\in P_k(K;\Sym)\text{ for all }K\in\Th,\;
   \tau(a)\text{ is single-valued at each }a\in\Vh\bigr\}.
\end{equation}
Functions $\tau \in\Sigh$ 
satisfy the boundary
conditions in \eqref{eq:SigmaBoundary}. 
The discrete space for the deflection $w$ is $\mathcal P_{k-2}(\Th)$. Let
$\Qh:L^2(\Omega)\to\mathcal P_{k-2}(\Th)$ denote the piecewise
$L^2$ projection. 

The discrete problem associated with \eqref{eq:continuous-two-field} is to find $(\sigma_h,w_h)\in\Sigh\times\mathcal P_{k-2}(\Th)$ such
that
\begin{equation}\label{eq:discrete-two-field}
\begin{aligned}
 a_t(\sigma_h,\tau_h)+b(\tau_h,w_h)&=0
 &&\text{for all }\tau_h\in\Sigh,\\
 b(\sigma_h,v_h)&=-(g,v_h)
 &&\text{for all }v_h\in\mathcal P_{k-2}(\Th).
\end{aligned}
\end{equation}
 Since $\dDiv\Sigh\subset\mathcal P_{k-2}(\Th)$, the second equation of \eqref{eq:discrete-two-field}  shows
\begin{equation}\label{eq:ap-three-4}
 \dDiv\sigma_h=Q_hg.
\end{equation}

For $\tau\in\Sig\cap H^1(\Omega;\Sym)$ with
$\Div\tau\in H^1(\Omega;\R^2)$, define $\Pi_h^\Sigma\tau$ by the
quasi-interpolation  of \cite[Section~3.1]{HuMaZhang2021},
with a modification at boundary vertices. At each vertex $a$, average the
values at $a$ of the elementwise $L^2$ projections of $\tau$ onto
$P_k(K;\Sym)$ over all incident triangles $K$. At a boundary vertex,
choose the symmetric tensor closest to this average in the Frobenius
norm subject to
\[
\begin{aligned}
 (\Pi_h^\Sigma\tau)(a)n_e &= 0
 &&\text{for every   edge $e$ on $\Gamma_F$ sharing $a$},\\
 n_e^T(\Pi_h^\Sigma\tau)(a)n_e &= 0
 &&\text{for every  edge $e$ on $\Gamma_{HSS}$  sharing  $a$}.
\end{aligned}
\]
The degrees of freedom \eqref{dof:moment-normal}--\eqref{dof:moment-airy}
of $\Pi_h^\Sigma\tau$ are set equal to the corresponding degrees of
freedom of $\tau$. Thus $\Pi_h^\Sigma\tau\in\Sigh$.
By integration by parts twice against $q\in P_{k-2}(K)$ and
\eqref{dof:moment-normal}--\eqref{dof:moment-hessian},
\begin{equation}\label{eq:moment-commuting}
 \dDiv\Pi_h^\Sigma\tau=\Qh(\dDiv\tau).
\end{equation}
By the scaling argument, it holds
\begin{equation}\label{eq:moment-interp-stability}
 \norm{\Pi_h^\Sigma\tau}_0+\norm{\Div\Pi_h^\Sigma\tau}_0
 \lesssim \norm{\tau}_1+\norm{\Div\tau}_1.
\end{equation}
For $\tau\in\Sig\cap H^{k+1}(\Omega;\Sym)$, the interpolation error holds
\begin{equation}\label{eq:moment-combined-approx}
 \norm{\tau-\Pi_h^\Sigma\tau}_0
 +h\norm{\Div(\tau-\Pi_h^\Sigma\tau)}_0
 \lesssim h^{k+1}\seminorm{\tau}_{k+1}.
\end{equation}

\begin{theorem}[Discrete stability]\label{thm:discrete-infsup}
There exists a constant independent of $h$ and $0<t\le t_0$ such that
\begin{equation}\label{eq:discrete-infsup}
 \sup_{0\ne\tau_h\in\Sigh}
 \frac{(\dDiv\tau_h,v_h)}{\norm{\tau_h}_{\Sig,t}}
 \gtrsim\norm{v_h}_0\qquad\forall v_h\in\mathcal P_{k-2}(\Th).
\end{equation}
Moreover, \eqref{eq:discrete-two-field} has a unique solution and
\begin{equation}\label{eq:discrete-stability-bound}
 \norm{\sigma_h}_{\Sig,t}+\norm{w_h}_0\lesssim\norm{g}_0.
\end{equation}
\end{theorem}

\begin{proof}
For $v_h\in\mathcal P_{k-2}(\Th)$, the proof of
Theorem~\ref{thm:continuous-wellposed} provides $\tau\in\Sig$ with
$\dDiv\tau=v_h$ and
$\norm{\tau}_1+\norm{\Div\tau}_1\lesssim\norm{v_h}_0$.
Set $\tau_h=\Pi_h^\Sigma\tau$. Then $\dDiv\tau_h=v_h$ by
\eqref{eq:moment-commuting} and $Q_hv_h=v_h$. By
\eqref{eq:Sigma-norm} and \eqref{eq:moment-interp-stability},
$\norm{\tau_h}_{\Sig,t}\lesssim\norm{v_h}_0$ uniformly for $0<t\le t_0$.
This proves \eqref{eq:discrete-infsup}. On the discrete kernel,
$\dDiv\tau_h=0$, so $a_t(\tau_h,\tau_h)=\norm{\tau_h}_{\Sig,t}^2$.
The Babu\v{s}ka--Brezzi condition \cite{BoffiBrezziFortin} gives \eqref{eq:discrete-stability-bound}.
\end{proof}

\begin{theorem}[Error estimates for smooth solutions]\label{thm:at-error}
Let the HC, HSS, and free boundary conditions be homogeneous, with
$|\Gamma_{HC}|>0$. Suppose that
$\sigma\in H^{k+1}(\Omega;\Sym)$ and $w\in H^{k-1}(\Omega)$. Then
\begin{align}
 \norm{\sigma-\sigma_h}_{\Sig,t}+\norm{w-w_h}_0
 &\lesssim (h^{k+1}+\sqrt{\lambdaT}\,h^k)\seminorm{\sigma}_{k+1}
           +h^{k-1}\bigl(\seminorm{g}_{k-1}+\seminorm{w}_{k-1}\bigr),
 \label{eq:graph-deflection-error}\\
 \enorm{\sigma-\sigma_h}
 &\lesssim (h^{k+1}+\sqrt{\lambdaT}\,h^k)\seminorm{\sigma}_{k+1}.
 \label{eq:at-error}
\end{align}
The constants are independent of $h$ and $0<t\le t_0$.
\end{theorem}

\begin{proof}
By the Babu\v{s}ka--Brezzi quasi-optimality estimate
\cite{BoffiBrezziFortin} and Theorem~\ref{thm:discrete-infsup},
\[
 \norm{\sigma-\sigma_h}_{\Sig,t}+\norm{w-w_h}_0
 \lesssim \norm{\sigma-\Pi_h^\Sigma\sigma}_{\Sig,t}+\norm{w-Q_hw}_0.
\]
By \eqref{eq:moment-commuting} and $\dDiv\sigma=g$,
\[
 \norm{\sigma-\Pi_h^\Sigma\sigma}_{\Sig,t}^2
 =\enorm{\sigma-\Pi_h^\Sigma\sigma}^2+\norm{g-Q_hg}_0^2.
\]
Since $g=\dDiv\sigma\in H^{k-1}(\Omega)$,
\eqref{eq:moment-combined-approx} and the $L^2$ projection estimates for
$g$ and $w$ prove \eqref{eq:graph-deflection-error}.

To prove \eqref{eq:at-error}, note that $\dDiv(\Pi_h^\Sigma\sigma-\sigma_h)=0$
by \eqref{eq:moment-commuting} and \eqref{eq:ap-three-4}.
Testing the first equations of \eqref{eq:continuous-two-field}
and \eqref{eq:discrete-two-field} with $\Pi_h^\Sigma\sigma-\sigma_h$
and subtracting yields
$a_t(\sigma-\sigma_h,\Pi_h^\Sigma\sigma-\sigma_h)=0$.
Consequently,
\begin{equation}\label{eq:at-best-approx}
 \enorm{\sigma-\sigma_h}^2+\enorm{\Pi_h^\Sigma\sigma-\sigma_h}^2
 =\enorm{\sigma-\Pi_h^\Sigma\sigma}^2.
\end{equation}
The bound \eqref{eq:at-error} follows from \eqref{eq:moment-combined-approx}.
\end{proof}

For the four-field scheme, let $\Sigma_h^{\mathrm{HZ},k}$ be the
Hu--Zhang space of degree $k$ \cite{HuZhang2015} with $\tau_{nn}=0$ on
$\Gamma_{HSS}$ and $\tau n=0$ on $\Gamma_F$, and let
$\mathrm{BDM}_h^{k-1}$ be the Brezzi--Douglas--Marini space of degree
$k-1$ \cite{BrezziDouglasMarini1985} with $p\cdot n=0$ on $\Gamma_F$.
By \eqref{eq:Sigma-h-defined},
\begin{equation}\label{eq:moment-HZ-BDM-graph}
 \Sigh=\{\tau_h\in\Sigma_h^{\mathrm{HZ},k}:
                   \Div\tau_h\in\mathrm{BDM}_h^{k-1}\}.
\end{equation}

\begin{lemma}[Divergence surjectivity]\label{lem:relations-discrete-spaces}
The boundary-constrained spaces satisfy
\begin{equation}\label{eq:Sigma-as-HZ-BDM-graph}
 \Div\Sigma_h^{\mathrm{HZ},k}=\mathcal P_{k-1}(\Th;\R^2),
 \qquad \Div\Sigh=\mathrm{BDM}_h^{k-1}.
\end{equation}
\end{lemma}
\begin{proof}
Since $|\Gamma_{HC}|>0$, the divergence maps the Hu--Zhang subspace
defined by $\tau_h n=0$ on $\Gamma_{HSS}\cup\Gamma_F$ onto
$\mathcal P_{k-1}(\Th;\R^2)$ by \cite[Theorem~4.1]{AznaranHuParker}.
This subspace lies in $\Sigma_h^{\mathrm{HZ},k}$, which proves the first
identity. For any $p_h\in\mathrm{BDM}_h^{k-1}$, the first identity
provides $\tau_h\in\Sigma_h^{\mathrm{HZ},k}$ with $\Div\tau_h=p_h$.
By \eqref{eq:moment-HZ-BDM-graph}, $\tau_h\in\Sigh$. The reverse inclusion
also follows from \eqref{eq:moment-HZ-BDM-graph}.
\end{proof}

\begin{remark}[Discrete four-field equivalence]\label{thm:discrete-equivalence}
Under the mixed HC/HSS/F boundary conditions,
the conforming discretization of \eqref{eq:unified-four-field} seeks
\[
\begin{aligned}
 \sigma_h \in\Sigma_h^{\mathrm{HZ},k},\;
  q_h  \in\mathrm{BDM}_h^{k-1},\;
 w_h \in\mathcal P_{k-2}(\Th),\;
 \phi_h \in\mathcal P_{k-1}(\Th;\R^2)
\end{aligned}
\]
such that
\begin{subequations}\label{eq:discrete-four-field}
\begin{align}
 (A\sigma_h,\tau_h)+(\phi_h,\Div\tau_h)&=0
 &&\forall\tau_h\in\Sigma_h^{\mathrm{HZ},k},                 \label{eq:discrete-four-field-a}\\
 \lambdaT(q_h,p_h)-(\phi_h,p_h)-(w_h,\diver p_h)&=0
 &&\forall p_h\in\mathrm{BDM}_h^{k-1},                       \label{eq:discrete-four-field-b}\\
 (\diver q_h,v_h)&=(g,v_h)
 &&\forall v_h\in\mathcal P_{k-2}(\Th),                                       \label{eq:discrete-four-field-c}\\
 (\Div\sigma_h-q_h,\psi_h)&=0
 &&\forall\psi_h\in\mathcal P_{k-1}(\Th;\R^2).                               \label{eq:discrete-four-field-d}
\end{align}
\end{subequations}
For a solution of \eqref{eq:discrete-four-field}, both $\Div\sigma_h$
and $q_h$ belong to $\mathcal P_{k-1}(\Th;\R^2)$. Hence
\eqref{eq:discrete-four-field-d} implies $q_h=\Div\sigma_h$, and
\eqref{eq:moment-HZ-BDM-graph} implies $\sigma_h\in\Sigh$. For
$\tau_h\in\Sigh$, the first equation of \eqref{eq:discrete-two-field}
follows by adding \eqref{eq:discrete-four-field-a} and
\eqref{eq:discrete-four-field-b} with $p_h=\Div\tau_h$. The second follows
from \eqref{eq:discrete-four-field-c}.
Conversely, let $(\sigma_h,w_h)$ solve \eqref{eq:discrete-two-field} and set
$q_h=\Div\sigma_h$. By the first identity in \eqref{eq:Sigma-as-HZ-BDM-graph},
there exists a unique
$\phi_h\in\mathcal P_{k-1}(\Th;\R^2)$ satisfying
\[
 (A\sigma_h,\tau_h)+(\phi_h,\Div\tau_h)=0
 \qquad\forall\tau_h\in\Sigma_h^{\mathrm{HZ},k}.
\]
Indeed, the kernel of $\Div$ in $\Sigma_h^{\mathrm{HZ},k}$ is contained
in $\Sigh$. Testing the two-field equation with these tensors yields
$(A\sigma_h,\tau_h)=0$.
For any $p_h\in\mathrm{BDM}_h^{k-1}$,
\eqref{eq:Sigma-as-HZ-BDM-graph} provides
$\tau_h\in\Sigh$ with $\Div\tau_h=p_h$. By \eqref{eq:discrete-two-field},
\[
 \lambdaT(q_h,p_h)-(\phi_h,p_h)-(w_h,\diver p_h)=0.
\]
By \eqref{eq:ap-three-4}, $\diver q_h=\dDiv\sigma_h=Q_hg$, so
\eqref{eq:discrete-four-field-c} holds. Equation
\eqref{eq:discrete-four-field-d} follows from $q_h=\Div\sigma_h$.
Thus the extension is unique.
\end{remark}
 
\subsection{\texorpdfstring{A load-dependent bound for the
bending moment}{A load-dependent bound for the bending moment}}

Throughout this subsection, assume homogeneous HC conditions on the
entire boundary.

Since $\seminorm{\sigma}_{k+1}$ in Theorem~\ref{thm:at-error} may depend
on $t$, this subsection bounds the  error directly in terms of
$\norm{g}_0$.
The low-regularity estimate relies on an interpolation for the bending moment in the following lemma  that remains valid for solutions with limited regularity.
The construction uses the following scalar quasi-interpolation.

Let $W_h^j:=H^1(\Omega)\cap\mathcal P_j(\Th)$ for $j\ge1$.
For each vertex $a$, fix an incident triangle $K_a$ and let
$\mathsf P_k^{K_a}$ be the $L^2(K_a)$ projection onto $P_k(K_a)$.
For $p\in H^1(\Omega)$, define $J_hp\in W_h^k$ by
\begin{equation}\label{eq:Jh-moments}
\begin{aligned}
 (J_hp)(a)&=(\mathsf P_k^{K_a}p)(a) &&\forall a\in\Vh,\\
 (p-J_hp,r)_e&=0 &&\forall r\in P_{k-2}(e),\quad e\in\Eh,\\
 (p-J_hp,q)_K&=0 &&\forall q\in P_{k-3}(K),\quad K\in\Th.
\end{aligned}
\end{equation}
The estimate holds, for $m=1,2$ and
$p\in H^m(\Omega)$,
\begin{equation}\label{eq:Jh-approx}
 \norm{p-J_hp}_{0,K}+h_K\seminorm{p-J_hp}_{1,K}
 \lesssim h_K^m\seminorm{p}_{m,\omega(K)}
 \qquad\forall K\in\Th.
\end{equation}

\begin{lemma}[Low-regularity approximation of the bending moment]
\label{lem:low-moment-approx}
Let $\Omega$ be a bounded, simply connected Lipschitz polygon.
There exists an interpolation
\[
 \mathcal I_h^\Sigma:
 H^1(\Omega;\Sym)\cap H(\dDiv,\Omega;\Sym)\longrightarrow\Sigh
\]
such that, for every $\tau$,
\begin{equation}\label{eq:low-moment-commuting}
 \dDiv\mathcal I_h^\Sigma\tau=\Qh(\dDiv\tau).
\end{equation}
Moreover,
\begin{equation}\label{eq:low-moment-approx}
 \norm{\tau-\mathcal I_h^\Sigma\tau}_0
 +h\norm{\Div(\tau-\mathcal I_h^\Sigma\tau)}_0
 \lesssim h\bigl(\seminorm{\tau}_1+\norm{\dDiv\tau}_0\bigr).
\end{equation}
If $\Div\tau\in H^1(\Omega;\R^2)$, then
\begin{equation}\label{eq:low-moment-div-approx}
 \norm{\Div(\tau-\mathcal I_h^\Sigma\tau)}_0
 \lesssim h\bigl(\seminorm{\Div\tau}_1+\norm{\dDiv\tau}_0\bigr).
\end{equation}
\end{lemma}

\begin{proof}
The proof is divided into three steps. \emph{Step 1 approximates  $\Div\tau$.}
Let $q=\Div\tau$. Applying a bounded linear right inverse of the divergence
(see \cite[Theorem~2.4]{ArnoldFalkWinther2006}) to $\diver q$ gives
$z\in H^1(\Omega;\R^2)$ such that
\[
 \diver z=\diver q,\qquad \norm{z}_1\lesssim\norm{\diver q}_0.
\]
Since $\diver(q-z)=0$ and $\Omega$ is simply connected, the stream function
theorem \cite[Theorem~I.3.1]{GiraultRaviart} yields a unique
$p\in H^1(\Omega)$ with $\int_\Omega p\dd x=0$ and $\curl p=q-z$.
Define
\[
 q_1:=I_h^{\mathrm{BDM}}z+\curl J_hp,
\]
where $I_h^{\mathrm{BDM}}$ is the canonical BDM interpolation of degree
$k-1$ \cite{BoffiBrezziFortin} and $J_h$ is the interpolation in
\eqref{eq:Jh-moments}. Since
$\curl J_hp\in\mathrm{BDM}_h^{k-1}$, the BDM commuting property gives
\[
 q_1\in\mathrm{BDM}_h^{k-1},\qquad
 \diver q_1=\Qh(\diver q).
\]

For $k\ge3$, the BDM degrees of freedom of
\cite[Proposition~2.3.2]{BoffiBrezziFortin} imply that
\[
 (I_h^{\mathrm{BDM}}z-z,v)_K=0
 \qquad\forall v\in\RT_0^\perp(K).
\]
Moreover, the tangential component of a rigid motion is constant on
each edge, and its scalar rotation is constant on $K$. Integration by parts
and the moment conditions \eqref{eq:Jh-moments} therefore give
\[
 (q_1-q,v)_K=0
 \qquad\forall v\in\RT_0^\perp(K),\quad K\in\Th.
\]
By the BDM approximation estimate and \eqref{eq:Jh-approx} with $m=1$,
\[
 \norm{q-q_1}_0
 \lesssim h\seminorm{z}_1+\seminorm{p}_1
 \lesssim \norm{q}_0+\norm{\diver q}_0.
\]
If $q\in H^1(\Omega;\R^2)$, the identity $\curl p=q-z$ implies
$\seminorm{p}_2\lesssim\seminorm{q}_1+\norm{\diver q}_0$.
It follows from \eqref{eq:Jh-approx} with $m=2$ that
\[
 \norm{q-q_1}_0
 \lesssim h\bigl(\seminorm{q}_1+\norm{\diver q}_0\bigr).
\]

\emph{Step 2 constructs $\mathcal I_h^\Sigma\tau$ with divergence $q_1$.} 
Following the two-step construction of \cite{HuZhang2015}, apply the
scalar interpolation $J_h$ from \eqref{eq:Jh-moments} componentwise to
$\tau$, that is, $(J_h\tau)_{ij}=J_h(\tau_{ij})$. The resulting
continuous piecewise polynomial tensor is symmetric and belongs to the
Hu--Zhang space. Since $n_e$ is constant on each edge, the edge conditions
in \eqref{eq:Jh-moments} imply that $J_h\tau$ and $\tau$ have the same
degrees of freedom in \eqref{dof:moment-normal}. The estimate \eqref{eq:Jh-approx}
with $m=1$ gives
\[
 \norm{\tau-J_h\tau}_0
 +h\norm{\Div J_h\tau}_0
 \lesssim h\seminorm{\tau}_1.
\]

For $v\in\RT_0^\perp(K)$, the following identity follows from Step~1
and integration by parts:
\begin{equation}\label{eq:low-moment-bubble-orthogonality}
 (q_1-\Div J_h\tau,v)_K
 =(q-\Div J_h\tau,v)_K
 =\langle(\tau-J_h\tau)n,v\rangle_{\partial K}=0,
\end{equation}
since $\symgrad(v)=0$ and $v|_e\in P_1(e;\R^2)$.

Let
\[
 \Sigma_{K,b}:=
 \{\tau\in P_k(K;\Sym):\tau n=0\text{ on }\partial K\}
\]
be the Hu--Zhang bubble space on $K$. By \eqref{eq:low-moment-bubble-orthogonality} and the identity
in \cite[proof of Lemma~3.2]{HuZhang2015} that $\Div\Sigma_{K,b}$
equals  the $L^2(K)$-orthogonal complement of $\RT_0^\perp(K)$ in
$P_{k-1}(K;\R^2)$, there exists  a $\tau_{b,K}\in\Sigma_{K,b}$  such that
\[
 \Div\tau_{b,K}=q_1-\Div J_h\tau,\qquad
 \norm{\tau_{b,K}}_{0,K}
 \lesssim h_K\norm{q_1-\Div J_h\tau}_{0,K}.
\]
Define
\begin{equation}\label{eq:low-moment-construction}
 (\mathcal I_h^\Sigma\tau)|_K
 :=(J_h\tau)|_K+\tau_{b,K}
 \qquad\forall K\in\Th.
\end{equation}
Since $\Div\mathcal I_h^\Sigma\tau=q_1\in\mathrm{BDM}_h^{k-1}$,
the inclusion $\mathcal I_h^\Sigma\tau\in\Sigh$ follows from
\eqref{eq:moment-HZ-BDM-graph}.

\emph{Step 3 establishes the commuting property and the error estimates.}
Since $\Div\mathcal I_h^\Sigma\tau=q_1$, Step~1 gives
\[
 \dDiv\mathcal I_h^\Sigma\tau=\diver q_1=\Qh(\dDiv\tau).
\]

By \eqref{eq:low-moment-construction} and the local bound for
$\tau_{b,K}$ in Step~2,
\begin{align*}
 \norm{\tau-\mathcal I_h^\Sigma\tau}_0
 &\lesssim \norm{\tau-J_h\tau}_0
          +h\norm{q_1-\Div J_h\tau}_0 \lesssim h\bigl(\seminorm{\tau}_1+\norm{q-q_1}_0\bigr),
\end{align*}
where $\norm{q}_0=\norm{\Div\tau}_0\lesssim\seminorm{\tau}_1$.
Moreover, $\Div(\tau-\mathcal I_h^\Sigma\tau)=q-q_1$.
Thus \eqref{eq:low-moment-approx} follows from the first bound for
$\norm{q-q_1}_0$ in Step~1, while the bound for $q\in H^1(\Omega;\R^2)$
establishes \eqref{eq:low-moment-div-approx}.
\end{proof}

\begin{theorem}
\label{thm:at-low-regularity}
Let $\Omega$ be a convex polygon with homogeneous HC conditions on
$\partial\Omega$. If $g\in L^2(\Omega)$, then
\begin{equation}\label{eq:at-low-regularity}
 \enorm{\sigma-\sigma_h}\lesssim h\norm{g}_0,
\end{equation}
with a constant independent of $h$ and $0<t\le t_0$.
\end{theorem}
\begin{proof}
The uniform regularity estimate for the clamped plate
\cite[Theorem~2.1]{ArnoldFalk1989}, together with
$\sigma=A^{-1}\symgrad(\phi)$ and $q=\Div\sigma$, gives
\begin{equation}\label{eq:clamped-load-regularity}
 \norm{\sigma}_1+\sqrt{\lambdaT}\norm{q}_1
 \lesssim\norm{g}_0.
\end{equation}

By \eqref{eq:low-moment-commuting} and \eqref{eq:ap-three-4},
$\dDiv(\mathcal I_h^\Sigma\sigma-\sigma_h)=0$. The orthogonality argument
leading to \eqref{eq:at-best-approx} thus applies to $\mathcal I_h^\Sigma\sigma$.
Since $\dDiv\sigma=g$, the bounds \eqref{eq:low-moment-approx} and
\eqref{eq:low-moment-div-approx} yield
\begin{align*}
 \enorm{\sigma-\sigma_h}
 &\le \enorm{\sigma-\mathcal I_h^\Sigma\sigma} \\
 &\lesssim h\bigl(\seminorm{\sigma}_1+\norm{g}_0
             +\sqrt{\lambdaT}(\seminorm{q}_1+\norm{g}_0)\bigr)
 \lesssim h\norm{g}_0,
\end{align*}
where the last step follows from \eqref{eq:clamped-load-regularity} and
the boundedness of $\sqrt{\lambdaT}$.
\end{proof}

\subsection{\texorpdfstring{$L^2$ error estimates for the
bending moment}{L2 error estimates for the bending moment}}

Throughout this subsection, let $\Omega$ be a convex polygon with
homogeneous HC conditions on the entire boundary. Define the discrete
vector potential space by
\begin{equation}\label{eq:potential-space}
 V_h:=\bigl\{v_h\in H^1(\diver,\Omega;\R^2)\cap\mathcal P_{k+1}(\Th;\R^2):
 v_h\text{ is }C^1\text{ at every mesh vertex}\bigr\}.
\end{equation}
By \cite[Remark~2.8 and Lemma~2.12]{HuMaZhang2021}, the discrete kernel
admits the identity
\[
 \K_h:=\{\tau_h\in\Sigh:\dDiv\tau_h=0\}=\symcurl V_h.
\]

The following discrete dual approximation is crucial for the optimal
$L^2$ error estimate for the smooth bending moments $\sigma$.
It provides the additional factor of $h$ in the duality argument.

\begin{lemma}[Discrete dual approximation]\label{lem:discrete-dual}
For every $F\in L^2(\Omega;\Sym)$, there exists a unique
$\xi_h\in\K_h$ such that
\begin{equation}\label{eq:discrete-dual}
 a_t(\tau_h,\xi_h)=(F,\tau_h)
 \qquad\forall\tau_h\in\K_h.
\end{equation}
Moreover,
\begin{equation}\label{eq:discrete-dual-stability}
 \enorm{\xi_h}\lesssim\norm{F}_0,
\end{equation}
and there exists $p_{1,h}\in W_h^1$ such that
\begin{equation}\label{eq:discrete-dual-approx}
 \norm{\lambdaT\Div\xi_h-\curl p_{1,h}}_0
 \lesssim h\norm{F}_0.
\end{equation}
The hidden constants are independent of $h$ and $0<t\le t_0$.
\end{lemma}

\begin{proof}
Since $a_t$ is an inner product on $\K_h$, the discrete dual problem
has a unique solution. Testing with $\xi_h$ and using the positive
definiteness of $A$ gives
\[
 \enorm{\xi_h}^2=(F,\xi_h)
 \le\norm{F}_0\norm{\xi_h}_0
 \lesssim\norm{F}_0\enorm{\xi_h},
\]
which proves \eqref{eq:discrete-dual-stability}.

Denote $\xi_h=\symcurl\Psi_h$ with $\Psi_h\in V_h$. Since
$\Div\symcurl\Psi_h=\tfrac12\curl\diver\Psi_h$, the mean-zero function
\[
 p_h:=\frac{\lambdaT}{2}
 \left(\diver\Psi_h-\frac{1}{|\Omega|}
                  \int_\Omega\diver\Psi_h\dd x\right)\in W_h^k
\]
satisfies $\curl p_h=\lambdaT\Div\xi_h$.

The piecewise $P_k$ pressure space of \cite{FalkNeilan2013} requires only
continuity at the vertices and therefore contains $W_h^k$.
For any $\chi_h\in W_h^k$, \cite[Lemma~3.1]{FalkNeilan2013} applied with
pressure $2\chi_h$ and velocity degree $k+1\ge4$ ensures the existence of
a continuous piecewise $P_{k+1}$ vector field $v_h$, $C^1$ at the
vertices, such that
\[
 \diver v_h=2\chi_h,\qquad \norm{v_h}_1\lesssim\norm{\chi_h}_0.
\]
Since $\diver v_h=2\chi_h\in H^1(\Omega)$, $v_h\in V_h$ by
\eqref{eq:potential-space}. Thus $\symcurl v_h\in\K_h$, with
$\Div(\symcurl v_h)=\curl\chi_h$ by \eqref{eq:div-symcurl}.
Testing \eqref{eq:discrete-dual} with $\symcurl v_h$ and using
$\curl p_h=\lambdaT\Div\xi_h$ yields
\[
 \bigl|(\Grad p_h,\Grad\chi_h)\bigr|
 =\bigl|(F-A\xi_h,\symcurl v_h)\bigr|
 \lesssim\norm{F}_0\norm{\chi_h}_0,
\]
where the last estimate follows from \eqref{eq:discrete-dual-stability}
and $\norm{\symcurl v_h}_0\lesssim\seminorm{v_h}_1$.

Let $f_h\in W_h^k$ be defined by
\[
 (f_h,\chi_h)=(\Grad p_h,\Grad\chi_h)
 \qquad\forall\chi_h\in W_h^k.
\]
Then $(f_h,1)=0$ and $\norm{f_h}_0\lesssim\norm{F}_0$.
Let $p$ be the mean-zero solution of $-\Delta p=f_h$ with homogeneous
Neumann boundary conditions. Convexity gives
$\norm{p}_2\lesssim\norm{f_h}_0$. By construction, $p_h$ is the
mean-zero Ritz projection of $p$ onto $W_h^k$. Taking $p_{1,h}$ to be
the mean-zero Ritz projection of $p$ onto $W_h^1$, the inclusion
$W_h^1\subset W_h^k$ and Ritz orthogonality imply
\[
 \norm{\lambdaT\Div\xi_h-\curl p_{1,h}}_0
 =\seminorm{p_h-p_{1,h}}_1
 \le\seminorm{p-p_{1,h}}_1
 \lesssim h\norm{p}_2
 \lesssim h\norm{F}_0.
\]
This proves \eqref{eq:discrete-dual-approx}.
\end{proof}

\begin{theorem}[Bending-moment $L^2$ error estimates]\label{thm:L2-error}
Let $(\sigma,w)$ and $(\sigma_h,w_h)$ solve
\eqref{eq:continuous-two-field} and \eqref{eq:discrete-two-field},
respectively.
\begin{enumerate}[label=(\roman*),leftmargin=*]
\item If $\sigma\in H^{k+1}(\Omega;\Sym)$, then
\begin{equation}\label{eq:L2-final}
 \norm{\sigma-\sigma_h}_0\lesssim h^{k+1}\seminorm{\sigma}_{k+1}.
\end{equation}
\item If $g\in L^2(\Omega)$, then
\begin{equation}\label{eq:L2-low-regularity}
 \norm{\sigma-\sigma_h}_0\lesssim h\norm{g}_0.
\end{equation}
\end{enumerate}
The hidden constants are independent of $h$ and $0<t\le t_0$.
\end{theorem}

\begin{proof}
For (i), set $e_h:=\Pi_h^\Sigma\sigma-\sigma_h$. By
\eqref{eq:moment-commuting} and \eqref{eq:ap-three-4}, $e_h\in\K_h$.
Choose $\xi_h$ and $p_{1,h}$ as in Lemma~\ref{lem:discrete-dual}
with $F=e_h$. The edge degrees of freedom \eqref{dof:moment-normal} imply
\[
 \int_K\Div(\Pi_h^\Sigma\sigma-\sigma)\dd x
 =\int_{\partial K}(\Pi_h^\Sigma\sigma-\sigma)n\dd s=0
 \qquad\forall K\in\Th.
\]
Since $\curl p_{1,h}$ is constant on each element, it is orthogonal
to $\Div(\Pi_h^\Sigma\sigma-\sigma)$ in $L^2(\Omega)$. Galerkin orthogonality on $\K_h$
and Lemma~\ref{lem:discrete-dual} now give
\begin{align*}
 \norm{e_h}_0^2
 &=a_t(\Pi_h^\Sigma\sigma-\sigma,\xi_h)\\
 &=(A(\Pi_h^\Sigma\sigma-\sigma),\xi_h)
   +(\Div(\Pi_h^\Sigma\sigma-\sigma),
      \lambdaT\Div\xi_h-\curl p_{1,h})\\
 &\lesssim
 \bigl(\norm{\Pi_h^\Sigma\sigma-\sigma}_0
      +h\norm{\Div(\Pi_h^\Sigma\sigma-\sigma)}_0\bigr)\norm{e_h}_0.
\end{align*}
The triangle inequality and \eqref{eq:moment-combined-approx} prove
\eqref{eq:L2-final}.

For (ii), positive definiteness of $A$ and \eqref{eq:at-low-regularity}
show 
\[
 \norm{\sigma-\sigma_h}_0
 \lesssim\enorm{\sigma-\sigma_h}
 \lesssim h\norm{g}_0.
\]
This concludes the proof.
\end{proof}

\section{\texorpdfstring{A posteriori error analysis}{A posteriori error analysis}}\label{sec:aposteriori}

This section derives a residual-based a posteriori error estimator for the
bending moment for the mixed HC/HSS/F partition of
Section~\ref{sec:model}, with $\Sig$ and $\Sigh$ as defined in
\eqref{eq:SigmaBoundary} and \eqref{eq:Sigma-h-defined}, respectively.
The estimator is reliable and globally efficient up to data
oscillation, with constants independent of the plate thickness.

\subsection{The residual error estimator}
\label{sec:residual-estimator}

For $\star\in\{HC,HSS,F\}$, write
$ 
 \mathcal E_h^\star
 :=\{e\in\mathcal E_h^\partial:e\subset\Gamma_\star\}.
$ 
Let $q_h:=\Div\sigma_h$.
For each $K\in\Th$, define 
\[
 R_{K}:=\rot(A\sigma_h-\lambdaT\symgrad(q_h))
 =\rot(A\sigma_h)-\tfrac{\lambdaT}{2}\nabla(\rot q_h),
\]
where the last equality follows from the identity
$2\rot\symgrad(q_h)=\nabla(\rot q_h)$. 
For $e=K^+\cap K^-$, choose $n_e$ to point out of $K^+$.
With the jump on a boundary edge interpreted as the trace, define
\begin{align*}
 J_{1,e}&:=\jump{n_e^T A\sigma_h s_e-\tfrac{\lambdaT}{2}\rot q_h},
 &&e\in\Ehi\cup\mathcal E_h^{HC},\\
 J_{2,e}&:=\jump{q_h\cdot s_e},
 &&e\in\Ehi\cup\mathcal E_h^{HC}\cup\mathcal E_h^{HSS},\\
 J_{3,e}&:=\jump{\partial_{s_e}(n_e^T A\sigma_h s_e)
                  -(\rot(A\sigma_h))\cdot s_e},
 &&e\in\Ehi\cup\mathcal E_h^{HC},\\
 J_{4,e}&:=\jump{s_e^T A\sigma_h s_e},
 &&e\in\Ehi\cup\mathcal E_h^{HC}\cup\mathcal E_h^{HSS}.
\end{align*}
For $e\in\mathcal E_h^{i}\cup\mathcal E_h^{\mathrm{HC}}$, the identity
$\symgrad(q_h)s_e-\partial_{s_e}q_h=\tfrac12(\rot q_h)n_e$
gives
\[
 \jump{(A\sigma_h-\lambdaT\symgrad(q_h))s_e
          +\lambdaT\partial_{s_e}q_h}
 =J_{1,e}n_e+J_{4,e}s_e.
\]
The table lists the residuals on each type of edge.
\[
\begin{array}{c|cccc}
 &J_{1,e}&J_{2,e}&J_{3,e}&J_{4,e}\\ \hline
 e\in\mathcal E_h^i&\checkmark&\checkmark&\checkmark&\checkmark\\
 e\in\mathcal E_h^{HC}&\checkmark&\checkmark&\checkmark&\checkmark\\
 e\in\mathcal E_h^{HSS}&--&\checkmark&--&\checkmark\\
 e\in\mathcal E_h^{F}&--&--&--&--
\end{array}
\]

The residual-based estimator for the discrete bending moment $\sigma_h$ reads
\begin{equation}\label{eq:ap-three-55}
 \eta^2:=\eta_M^2+\eta_q^2+\eta_A^2+\osc_t^2(g),
\end{equation}
where
\begin{equation}\label{eq:ap-three-56}
\begin{aligned}
\eta_M^2:=&\sum_{K\in\mathcal{T}_h}
 \min\left\{h_K^2,\frac{h_K^4}{\lambdaT}\right\}\|R_{K}\|_{0,K}^2
 +\sum_{e\in\mathcal E_h^i\cup\mathcal E_h^{HC}}
 \min\left\{h_e,\frac{h_e^3}{\lambdaT}\right\}\|J_{1,e}\|_{0,e}^2,
\end{aligned}
\end{equation}
\begin{equation*}
 \eta_q^2:=
 \sum_{e\in\mathcal E_h^i\cup\mathcal E_h^{HC}\cup\mathcal E_h^{HSS}}
 \min\{\lambdaT h_e,\lambdaT^{3/2}\}\|J_{2,e}\|_{0,e}^2,
\end{equation*}
\begin{equation}\label{eq:ap-three-58}
\begin{aligned}
\eta_A^2:={}&\sum_{K\in\mathcal{T}_h}\min\{h_K^4,\lambdaT h_K^2\}
                   \|\rot R_{K}\|_{0,K}^2
 +\sum_{e\in\Ehi\cup\mathcal E_h^{HC}}
       \min\{h_e^3,\lambdaT h_e\}\|J_{3,e}\|_{0,e}^2\\
 &+\sum_{e\in\Ehi\cup\mathcal E_h^{HC}\cup\mathcal E_h^{HSS}}
       h_e\|J_{4,e}\|_{0,e}^2,
\end{aligned}
\end{equation}
and
\[
 \osc_t^2(g):=\sum_{K\in\mathcal{T}_h}(h_K^4+\lambdaT h_K^2)\|g-Q_hg\|_{0,K}^2.
\]

\begin{remark}[Kirchhoff--Love limit]
For homogeneous boundary data, the estimator in
\eqref{eq:ap-three-55}--\eqref{eq:ap-three-58} with
the weights and residuals evaluated at their limits as $t\to0$
is equivalent to the estimator in
\cite[(4.1)]{HuMaZhangAdaptive} for the Kirchhoff--Love plate.
The two discrete bending moment spaces, however, differ in the
boundary conditions imposed on $\Gamma_F$.
In addition to $\tau_{nn}=0$, the present space $\Sigh$ requires
$ 
 \tau_{sn}=0$ and $ (\Div\tau)\cdot n=0$ on  $ \Gamma_F,
$  
whereas  the space in \cite{HuMaZhangAdaptive}
requires
$
 (\Div\tau)\cdot n+\partial_s\tau_{sn}=0$  
 on   $  \Gamma_F
$
together with the corresponding corner conditions.
\end{remark}

\begin{remark}[Soft boundary conditions]
For $e\in\mathcal E_h^{SC}\cup\mathcal E_h^{SSS}$, define
\[
 J_{5,e}:=s_e^T(A\sigma_h-\lambdaT\symgrad(q_h))s_e
 =s_e^T A\sigma_h s_e-\lambdaT\partial_{s_e}(q_h\cdot s_e).
\]
The sums involving $J_{1,e}$ and $J_{3,e}$ are extended to
$\Ehi\cup\mathcal E_h^{HC}\cup\mathcal E_h^{SC}$.
The only new term in $\eta^2$ is
\[
 \sum_{e\in\mathcal E_h^{SC}\cup\mathcal E_h^{SSS}}
 \min\left\{h_e,\frac{h_e^3}{\lambdaT}\right\}
 \|J_{5,e}\|_{0,e}^2.
\]
Indeed, for $e\in\mathcal E_h^{SC}\cup\mathcal E_h^{SSS}$,
the identity $\diver v=2\partial_{s_e}(v\cdot s_e)$
and an integration by parts lead to
\[
 \tfrac{\lambdaT}{2}(q_h\cdot s_e,\diver v)_e
 =-\lambdaT(\partial_{s_e}(q_h\cdot s_e),v\cdot s_e)_e
 +\lambdaT[(q_h\cdot s_e)(v\cdot s_e)]_{\partial e}.
\]
The proof of reliability for the SC and SSS boundary conditions
further requires an estimate of the endpoint terms arising from
integration by parts and a stable potential representation.
The details are omitted.
\end{remark}

The hidden constants may depend on $\Omega$, the fixed compliance
tensor $A$, the boundary partition, the polynomial degree, and the mesh
shape regularity, but are independent of $h$ and $0<t\le t_0$.

\subsection{Auxiliary results}
\label{sec:ap-auxiliary}

For the mixed HC/HSS/F partition, let \begin{equation}
\begin{aligned}
V_\Gamma :=  \{&v\in H^1(\diver,\Omega;\R^2) :\;
(v\cdot n)|_E\in\mathbb P_0(E)
\quad\text{for each straight segment } E\subset\Gamma_{HSS},\\
& v=0,\quad \diver v=0 \quad\text{on } \Gamma_F\}.
\end{aligned}
\end{equation}
By \eqref{eq:div-symcurl} and \eqref{eq:edge-symcurl},
$\symcurl V_\Gamma\subseteq\Sig\cap\ker(\dDiv)$.
The following lemma gives a stable potential in $V_\Gamma$ for each
function in this kernel.

\begin{lemma}[Stable potential representation]
\label{lem:potential-regularity-three-bc}
For each $\tau\in\Sig$ satisfying $\dDiv\tau=0$, there
exists $\Phi\in V_\Gamma$ such that $\tau=\symcurl\Phi$ and
\begin{equation}\label{eq:ap-three-12}
 |\Phi|_1+\|\diver\Phi\|_0
 +\sqrt{\lambdaT}\,|\diver\Phi|_1
 \lesssim\enorm{\tau}.
\end{equation}
\end{lemma}
\begin{proof}
For $u\in H^2(\Omega)$ with $u=0$ on $\Gamma_{HC}\cup\Gamma_{HSS}$
and $\partial_nu=0$ on $\Gamma_{HC}$, integration by parts with the
traces in \eqref{eq:SigmaBoundary} yields
$(\tau,\Grad^2u)=(\dDiv\tau,u)=0$.
Lemma~3.2 of \cite{HuMaZhangAdaptive}
provides $\Phi\in H^1(\Omega;\R^2)$ with $\symcurl\Phi=\tau$
and $\Phi\cdot n$ constant on each straight HSS segment.
When $\Gamma_F$ is nonempty, its connectedness allows the choice
$\Phi=0$ on $\Gamma_F$.
If $\Gamma_F=\varnothing$, the representative is fixed by
\begin{equation}\label{eq:RT-normalization}
(\Phi,r)=0\qquad
\text{for all }r\in\RT.
\end{equation}

The identity $2\Div\tau=\curl(\diver\Phi)$ implies
$\diver\Phi\in H^1(\Omega)$. On each free edge, $\tau\cdot n=0$ and
$\Phi=0$ imply
\[
 0=s\cdot (\tau n)
   =\partial_s( \Phi\cdot s)-\tfrac12 \diver\Phi 
   =-\tfrac12  \diver\Phi .
\]
Hence $\Phi\in V_\Gamma$.

By Korn's inequality for $\symcurl$, with the zero trace on
$\Gamma_F$ or the normalization \eqref{eq:RT-normalization},
$|\Phi|_1\lesssim\|\tau\|_0$. Together with
$\|\diver\Phi\|_0\lesssim|\Phi|_1$ and
$|\diver\Phi|_1=2\|\Div\tau\|_0$, this proves \eqref{eq:ap-three-12}.
\end{proof}

Recall $V_h$   in \eqref{eq:potential-space}. Let
\[
 V_{h,\Gamma}:=V_h\cap V_\Gamma,\qquad
 W_{h,\Gamma}^k:=\{\zeta_h\in W_h^k:\zeta_h=0\text{ on }\Gamma_F\}.
\]
The   boundary conditions in $V_\Gamma$  show
$\symcurl V_{h,\Gamma}\subset\Sigh\cap\ker(\dDiv)$.
The following interpolations preserve the boundary conditions and commute
with the divergence.

\begin{lemma}[Boundary-preserving interpolation]\label{lem:boundary-commuting}
There exist interpolations
$\IhV:V_\Gamma\to V_{h,\Gamma}$ and
$S_h^\Gamma:\{\zeta\in H^1(\Omega):\zeta=0\text{ on }\Gamma_F\}
\to W_{h,\Gamma}^k$ such that, for $v\in V_\Gamma$ and
$\zeta\in H^1(\Omega)$ with $\zeta=0$ on $\Gamma_F$, it holds
\begin{equation}\label{eq:boundary-commuting-estimates}
\begin{aligned}
 \diver\IhV v
 &=S_h^\Gamma(\diver v),\\
 (\diver(v-\IhV v),1)_K&=0,\\
 (\IhV v)\cdot n&=v\cdot n
 \quad\text{on }\Gamma_{HSS},\\
 \IhV v&=0,\quad
 \diver\IhV v=0
 \quad\text{on }\Gamma_F,\\
 \|v-\IhV v\|_{0,K}
 +h_K|v-\IhV v|_{1,K}
 &\lesssim h_K|v|_{1,\omega(K)},\\
 \|\zeta-S_h^\Gamma\zeta\|_{0,K}
 &\lesssim\min\{\|\zeta\|_{0,\omega(K)},
 h_K|\zeta|_{1,\omega(K)}\},\\
 |S_h^\Gamma\zeta|_{1,K}&\lesssim|\zeta|_{1,\omega(K)}.
\end{aligned}
\end{equation}
\end{lemma}
\begin{proof}
The construction and proof are given in
Appendix~\ref{app:boundary-interpolation}.
\end{proof}

By \eqref{eq:boundary-commuting-estimates}, the divergence of
$\Phi-\IhV\Phi$ has zero mean on each element. This is precisely the
compatibility condition for the local divergence problems in the
following decomposition.

\begin{lemma}[Decomposition based on local divergence liftings]
\label{lem:regular-decomposition-three-bc}
Let $E\in H^1(\diver,\Omega;\R^2)$ satisfy
$(\diver E,1)_K=0$ for each $K\in\Th$.
There exist $\rho\in H_0^1(\Omega;\R^2)$ and $\omega\in H^2(\Omega)$
such that $E=\rho+\curl\omega$, $\diver\rho=\diver E$,
$\rho|_K\in H_0^1(K;\R^2)$ for every $K\in\Th$, and
\begin{equation}\label{eq:ap-regular-decomposition-estimate}
 \|\rho\|_{0,K}+h_K|\rho|_{1,K}
 \lesssim h_K\|\diver E\|_{0,K},\qquad
 |\omega|_2\lesssim |E|_1+\|\diver E\|_0.
\end{equation}
If $E\in V_\Gamma$ and $E\cdot n=0$ on $\Gamma_{HSS}$, then $\diver\rho=0$ on $\Gamma_F$ and
$\omega$ satisfies
\begin{equation}\label{eq:ap-regular-decomposition-boundary}
 \partial_s\omega=0\quad\text{on }\Gamma_{HSS},\qquad
 \omega=\partial_n\omega=0\quad\text{on }\Gamma_F.
\end{equation}
\end{lemma}
\begin{proof}
Since $(\diver E,1)_K=0$, the local divergence lifting defines
$\rho|_K\in H_0^1(K;\R^2)$ with $\diver\rho=\diver E$ on $K$ and
$|\rho|_{1,K}\lesssim\|\diver E\|_{0,K}$. This shows
$\rho\in H_0^1(\Omega;\R^2)$, and the elementwise Poincar\'e
inequality yields the first estimate in
\eqref{eq:ap-regular-decomposition-estimate}.
Since $\diver(E-\rho)=0$ and $\Omega$ is simply connected, there exists
$\omega\in H^2(\Omega)$ with $E-\rho=\curl\omega$.  Hence
\[
 |\omega|_2\lesssim|E-\rho|_1
 \lesssim|E|_1+\|\diver E\|_0.
\]
Note  that  $\rho|_{\partial\Omega}=0$ shows
$\partial_s\omega=E\cdot n$ and $\partial_n\omega=-E\cdot s$
on the boundary.  Thus \eqref{eq:ap-regular-decomposition-boundary}
follows after subtracting a constant.
The condition $\diver\rho=0$ on $\Gamma_F$
follows from $\diver\rho=\diver E$.
\end{proof}

Define
\[
 W_\Gamma^A:=\{v\in H^2(\Omega):
 \partial_sv=0\text{ on }\Gamma_{HSS},\quad
 v=\partial_nv=0\text{ on }\Gamma_F\}.
\]
Let $W_{h,\Gamma}^{A,5}\subset W_\Gamma^A$ be the quintic Argyris
space. Following \cite[Section~3.3]{ChenHuHuangMan2018}, define
a quasi-interpolation operator
$\mathcal A_h^\Gamma:W_\Gamma^A\to W_{h,\Gamma}^{A,5}$
that preserves the vertex values and modifies the boundary
degrees of freedom to preserve the boundary conditions.
In particular, $\mathcal A_h^\Gamma v=v$ on $\Gamma_{HSS}$ and
$\mathcal A_h^\Gamma v=\partial_n\mathcal A_h^\Gamma v=0$
on $\Gamma_F$. 
A similar scaling argument, together with the trace inequality,
yields
\begin{equation}\label{eq:argyrisestimate}
\begin{aligned}
 \|v-\mathcal A_h^\Gamma v\|_{0,K}
 +h_K|v-\mathcal A_h^\Gamma v|_{1,K}
 +h_K^2|v-\mathcal A_h^\Gamma v|_{2,K}
 &\lesssim h_K^2|v|_{2,\omega(K)},\\
 \|v-\mathcal A_h^\Gamma v\|_{0,e}
 +h_e\|\partial_n(v-\mathcal A_h^\Gamma v)\|_{0,e}
 &\lesssim h_e^{3/2}|v|_{2,\omega(e)}.
\end{aligned}
\end{equation}
Since $k\ge3$, the polynomial degree and the single-valued vertex
Hessians of the Argyris space imply
$\curl W_{h,\Gamma}^{A,5}\subset V_{h,\Gamma}$.

\subsection{Reliability}

Let $(\widehat\sigma,\widehat w)\in\Sig\times L^2(\Omega)$ solve the
auxiliary problem
\begin{equation}\label{eq:projected-load-problem}
\begin{aligned}
 a_t(\widehat\sigma,\tau)-(\dDiv\tau,\widehat w)&=0
 &&\forall\tau\in\Sig,\\
 (\dDiv\widehat\sigma,v)&=(Q_hg,v)
 &&\forall v\in L^2(\Omega).
\end{aligned}
\end{equation}
In particular, $\dDiv\widehat\sigma=Q_hg$.

\begin{lemma}[Data oscillation]
\label{lem:oscillation-three-bc}
The continuous and auxiliary solutions satisfy
\begin{equation}\label{eq:ap-three-63}
 \enorm{\sigma-\widehat\sigma}\lesssim\osc_t(g).
\end{equation}
\end{lemma}

\begin{proof}
Subtracting \eqref{eq:projected-load-problem} from
\eqref{eq:continuous-two-field} shows that
$\dDiv(\sigma-\widehat\sigma)=g-Q_hg$ and
$a_t(\sigma-\widehat\sigma,\tau)=0$ for every
$\tau\in\Sig\cap\ker(\dDiv)$. Thus $\sigma-\widehat\sigma$ minimizes
$\enorm{\cdot}$ among all  functions in $\Sig$ with $\diver\Div$ equal to $g-Q_hg$.

On each $K$, the residual $r_K:=(g-Q_hg)|_K$ is orthogonal to $P_1(K)$
since $k\ge3$. Let $\Delta z_K=r_K$ with $\partial_nz_K=0$ on $\partial K$.
Then $\|\nabla z_K\|_{0,K}\lesssim h_K\|r_K\|_{0,K}$ and
$(\nabla z_K,a)_K=-(r_K,a\cdot x)_K=0$ for every $a\in\R^2$.
Let $b_K:=\lambda_1\lambda_2\lambda_3$ and set
\[
 p_K:=\nabla z_K-
 \frac{(\nabla z_K,x^\perp)_K}{(\curl b_K,x^\perp)_K}\,\curl b_K.
\]
Since $b_K=0$ on $\partial K$, $\curl b_K$ has zero mean and zero
normal trace, and $(\curl b_K,x^\perp)_K=-2\int_K b_K\dd x\ne0$.
Thus $p_K\in H_0(\diver,K)$ is orthogonal to $\RT_0^\perp(K)$ and
$\diver p_K=r_K$. Subtracting the centroid of $K$ from $x$ in the
numerator and scaling give
$\|p_K\|_{0,K}\lesssim\|\nabla z_K\|_{0,K}\lesssim h_K\|r_K\|_{0,K}$.
The Neumann problem for linear elasticity on $K$ and Korn's
inequality yield
$\tau_K\in H(\Div,K;\Sym)$ such that
\[
 \Div\tau_K=p_K,\qquad \tau_K n=0\ \text{on }\partial K,\qquad
 \|\tau_K\|_{0,K}\lesssim h_K^2\|r_K\|_{0,K}.
\]
After zero extension, $\sum_{K\in\mathcal{T}_h}\tau_K\in\Sig$ and
$\dDiv\sum_{K\in\mathcal{T}_h}\tau_K=g-Q_hg$, since both $\tau_K n$ and $p_K\cdot n$
vanish on $\partial K$. The minimizing property gives
\[
 \enorm{\sigma-\widehat\sigma}^2
 \le \enorm{\sum_{K\in\mathcal{T}_h}\tau_K}^2
 \lesssim\sum_{K\in\mathcal{T}_h}(h_K^4+\lambdaT h_K^2)\|r_K\|_{0,K}^2
 =\osc_t^2(g).
\]
This concludes the proof.
\end{proof}

The following robust trace estimate follows the ideas
in \cite[proof of Theorem~3]{GallistlSchedensack2025}. 
For each $\zeta\in H^1(\Omega)$ with $\zeta=0$ on $\Gamma_F$, the 
quasi-interpolation $S_h^\Gamma$ satisfies 
\begin{equation}\label{eq:ap-weighted-trace}
\sum_{e\in\mathcal E_h^i\cup\mathcal E_h^{HC}\cup\mathcal E_h^{HSS}}
 \max\left\{\frac{\lambdaT}{h_e},\sqrt{\lambdaT}\right\}
 \|\zeta-S_h^\Gamma\zeta\|_{0,e}^2
 \lesssim\|\zeta\|_0^2+\lambdaT|\zeta|_1^2.
\end{equation}
For each edge $e$, let $K_e\in\Th$ satisfy $e\subset\partial K_e$.
If $h_e\le\sqrt{\lambdaT}$, the trace inequality and
\eqref{eq:boundary-commuting-estimates} imply
\[
 \|\zeta-S_h^\Gamma\zeta\|_{0,e}^2
 \lesssim h_e|\zeta|_{1,\omega(K_e)}^2.
\]
If $h_e>\sqrt{\lambdaT}$, the multiplicative trace inequality,
the stability of $S_h^\Gamma$ in \eqref{eq:boundary-commuting-estimates}, and Young's
inequality yield
\[
 \sqrt{\lambdaT}\,
 \|\zeta-S_h^\Gamma\zeta\|_{0,e}^2
 \lesssim
 \|\zeta\|_{0,\omega(K_e)}^2
 +\lambdaT|\zeta|_{1,\omega(K_e)}^2.
\]
Summation over the edges and finite overlap prove
\eqref{eq:ap-weighted-trace}.
 
The following theorem establishes the reliability of the residual
error estimator $\eta$ uniformly with respect to the plate thickness $t$.
\begin{theorem}[Upper bound]
\label{thm:reliability-three-bc}
Let $(\sigma,w)$ and $(\sigma_h,w_h)$ solve
\eqref{eq:continuous-two-field} and \eqref{eq:discrete-two-field},
respectively. Then
$\enorm{\sigma-\sigma_h}\lesssim\eta$.
\end{theorem}

\begin{proof}
By \eqref{eq:projected-load-problem} and \eqref{eq:ap-three-4},
$\dDiv(\widehat\sigma-\sigma_h)=0$.   Lemma~\ref{lem:potential-regularity-three-bc} shows that 
there exists $\Phi\in V_\Gamma$ such that
\begin{align}\label{eq:phiest}
\widehat\sigma-\sigma_h=\symcurl\Phi,\qquad
 |\Phi|_1+\|\diver\Phi\|_0+\sqrt{\lambdaT}\,|\diver\Phi|_1
 \lesssim\enorm{\widehat\sigma-\sigma_h}.
\end{align}
Testing \eqref{eq:projected-load-problem} with $\symcurl\Phi$ yields
$\enorm{\widehat\sigma-\sigma_h}^2=-a_t(\sigma_h,\symcurl\Phi)$.

Lemmas~\ref{lem:boundary-commuting}
and~\ref{lem:regular-decomposition-three-bc} give the decomposition
\[
 \Phi-\IhV\Phi=\rho+\curl\omega,\qquad
 \diver\rho=(I-S_h^\Gamma)\diver\Phi,
\]
with $\rho|_K\in H_0^1(K;\R^2)$ and $\omega\in W_\Gamma^A$.
Let  $\chi:=\omega-\mathcal A_h^\Gamma\omega$.
Since $\IhV\Phi,\curl\mathcal A_h^\Gamma\omega\in V_{h,\Gamma}$
and $\symcurl V_{h,\Gamma}\subseteq\Sigh\cap\ker(\dDiv)$,
the first equations of \eqref{eq:projected-load-problem}
and \eqref{eq:discrete-two-field}, together with
$\Div\symcurl\curl\chi=0$, yield
\begin{align}
\label{eq:IoneItwo}\enorm{\widehat\sigma-\sigma_h}^2
 =-a_t(\sigma_h,\symcurl\rho)
  -(A\sigma_h,\symcurl\curl\chi)
 =:I_1+I_2.
\end{align}
Note that $\rho|_K\in H_0^1(K;\R^2)$ for all $K\in\mathcal{T}_h$, and
$\diver\rho=0$ on $\Gamma_F$. This and elementwise integration by parts
with \eqref{eq:div-symcurl} yield 
\begin{align}\label{eq:Ione}
     I_1=-\sum_{K\in\mathcal{T}_h}(R_{K},\rho)_K
 +\tfrac{\lambdaT}{2}
 \sum_{e\in\Ehi\cup\mathcal E_h^{HC}\cup\mathcal E_h^{HSS}}
 (J_{2,e},\diver\rho)_e.
\end{align}
Since $\diver\rho=(I-S_h^\Gamma)\diver\Phi$,
\eqref{eq:ap-regular-decomposition-estimate} and
\eqref{eq:boundary-commuting-estimates} lead to
\[
 \|\rho\|_{0,K}
 \lesssim h_K\|\diver\rho\|_{0,K}
 \lesssim \min\bigl\{
 h_K\|\diver\Phi\|_{0,\omega(K)},
 h_K^2|\diver\Phi|_{1,\omega(K)}\bigr\}.
\]
Summing over $K$ and using the finite overlap of the patches
$\omega(K)$ results in
\[
 \sum_{K\in\mathcal{T}_h} \max\bigl\{h_K^{-2},\lambdaT h_K^{-4}\bigr\}
        \|\rho\|_{0,K}^2
 \lesssim \|\diver\Phi\|_0^2+\lambdaT|\diver\Phi|_1^2.
\]
By the Cauchy--Schwarz inequality with the reciprocal element weights,
\[
\begin{aligned}
 \left|\sum_{K\in\mathcal{T}_h}(R_{K},\rho)_K\right|
 &\le
 \left(\sum_K\min\bigl\{h_K^2,h_K^4/\lambdaT\bigr\}
                \|R_{K}\|_{0,K}^2\right)^{1/2}
 \left(\sum_K\max\bigl\{h_K^{-2},\lambdaT h_K^{-4}\bigr\}
                \|\rho\|_{0,K}^2\right)^{1/2} \\
 &\lesssim \eta_M
 \bigl(\|\diver\Phi\|_0^2+\lambdaT|\diver\Phi|_1^2\bigr)^{1/2}.
\end{aligned}
\]
For the second term in \eqref{eq:Ione},  the Cauchy--Schwarz inequality and
\eqref{eq:ap-weighted-trace} with $\zeta=\diver\Phi$ lead to
\[
\begin{aligned}
 \frac{\lambdaT}{2}
 \left|\sum_e(J_{2,e},\diver\rho)_e\right|
 &\le \frac{\eta_q}{2}
 \left(\sum_e\max\{\lambdaT/h_e,\sqrt{\lambdaT}\}
       \|(I-S_h^\Gamma)\diver\Phi\|_{0,e}^2\right)^{1/2} \\
 &\lesssim \eta_q
 \bigl(\|\diver\Phi\|_0^2+\lambdaT|\diver\Phi|_1^2\bigr)^{1/2}.
\end{aligned}
\]
The above two bounds show
\begin{equation}\label{eq:ap-vector-weighted-bounds}
  |I_1| 
 \lesssim (\eta_M+\eta_q)
 \bigl(\|\diver\Phi\|_0+\sqrt{\lambdaT}\,|\diver\Phi|_1\bigr).
\end{equation}

To estimate $I_2$, note that $\chi$ vanishes at every vertex.
On each HSS edge, $\chi$ is constant and hence zero. On each free
edge, both $\chi$ and $\partial_n\chi$ vanish.
For any $z\in W_\Gamma^A$ that vanishes at all vertices of $\mathcal{T}_h$,
integration by parts on each element and then along each edge gives
\begin{equation}\label{eq:ap-airy-residual}
\begin{aligned}
 (A\sigma_h,\symcurl\curl z)
 ={}&\sum_{K\in\Th}(\rot R_{K},z)_K
 +\sum_{e\in\Ehi\cup\mathcal E_h^{HC}}(J_{3,e},z)_e\\
 &+\sum_{e\in\Ehi\cup\mathcal E_h^{HC}\cup\mathcal E_h^{HSS}}
 (J_{4,e},\partial_{n_e}z)_e .
\end{aligned}
\end{equation}
 The element
and edge residuals satisfy
\[
 \rot R_{K}=\rot\rot(A\sigma_h),\qquad
 J_{3,e}=\partial_{s_e}J_{1,e}-\jump{R\cdot s_e},
\]
where $R|_K=R_{K}$ and $e\in\Ehi\cup\mathcal E_h^{HC}$.
The second identity follows by cancellation of the tangential
derivatives of $\tfrac{\lambdaT}{2}\rot q_h$.
The choice of $z=\chi$ in \eqref{eq:ap-airy-residual}, 
\eqref{eq:argyrisestimate}, the Cauchy--Schwarz inequality, and
finite patch overlap imply
\[
\begin{aligned}
 |I_2|^2\lesssim|\omega|_2^2\bigg(&
 \sum_{K\in\mathcal{T}_h} h_K^4\|\rot R_{K}\|_{0,K}^2
 +\sum_{e\in\Ehi\cup\mathcal E_h^{HC}}h_e^3\|J_{3,e}\|_{0,e}^2 +\sum_{e\in\Ehi\cup\mathcal E_h^{HC}\cup\mathcal E_h^{HSS}}
 h_e\|J_{4,e}\|_{0,e}^2\bigg).
\end{aligned}
\]The weights $h_K^4$ and $h_e^3$
coincide with those in \eqref{eq:ap-three-58} whenever
$h_K^2\le\lambdaT$ and $h_e^2\le\lambdaT$, respectively.
If $h_K^2>\lambdaT$, the inverse inequality yields
\[
 h_K^4\|\rot R_{K}\|_{0,K}^2
 \lesssim h_K^2\|R_{K}\|_{0,K}^2.
\]
If $h_e^2>\lambdaT$,  the inverse
inequality on $e$  and the   trace inequality give
\[
 h_e^3\|J_{3,e}\|_{0,e}^2
 \lesssim h_e\|J_{1,e}\|_{0,e}^2
 +\sum_{K:\,e\subset\partial K}h_K^2\|R_{K}\|_{0,K}^2.
\]
In this case $\min\{h_e,h_e^3/\lambdaT\}=h_e$ and, since
$h_K\simeq h_e$ for each element $K$ containing $e$, $\min\{h_K^2,h_K^4/\lambdaT\}\simeq h_K^2$. 
By \eqref{eq:ap-regular-decomposition-estimate}, the local $H^1$ error
bound in \eqref{eq:boundary-commuting-estimates}, and the finite
overlap of the patches,
\[
 |\omega|_2
 \lesssim |\Phi-\IhV\Phi|_1
 \lesssim |\Phi|_1.
\]
Summing the residual bounds proves
\begin{equation}\label{eq:ap-airy-weighted-bounds}
 |I_2|\lesssim(\eta_M+\eta_A)|\omega|_2
 \lesssim(\eta_M+\eta_A)|\Phi|_1.
\end{equation}
Substituting \eqref{eq:ap-vector-weighted-bounds} and
\eqref{eq:ap-airy-weighted-bounds} into \eqref{eq:IoneItwo} and
applying \eqref{eq:phiest} gives
$\enorm{\widehat\sigma-\sigma_h}\lesssim\eta_M+\eta_q+\eta_A$.
The triangle inequality and Lemma~\ref{lem:oscillation-three-bc} conclude the proof.
\end{proof}

\subsection{Efficiency}
The test functions for $\eta_M$ and $\eta_A$ follow the constructions
in \cite[Section~4]{HuMaZhangAdaptive} and \cite{ChenHuHuangMan2018},
respectively.

Let $v\in V_\Gamma$ satisfy $v\cdot n=0$ on $\Gamma_{HSS}$.
By \eqref{eq:div-symcurl}, the shear contribution to
$-a_t(\sigma_h,\symcurl v)$ on $K$ is
\[
 -\tfrac{\lambdaT}{2}(q_h,\curl(\diver v))_K
 =-\tfrac{\lambdaT}{2}(\rot q_h,\diver v)_K
  +\tfrac{\lambdaT}{2}(q_h\cdot s,\diver v)_{\partial K},
\]
where $s$ is the tangent associated with the outward normal to $K$.
Elementwise integration by parts  shows
\begin{equation}\label{eq:ap-vector-residual}
\begin{aligned}
 -a_t(\sigma_h,\symcurl v)
 ={}&-\sum_{K\in\mathcal{T}_h}(R_{K},v)_K
 +\sum_{e\in\Ehi\cup\mathcal E_h^{HC}}(J_{1,e},v\cdot n_e)_e\\
 &+\sum_{e\in\Ehi\cup\mathcal E_h^{HC}\cup\mathcal E_h^{HSS}}
 \Bigl((J_{4,e},v\cdot s_e)_e
       +\tfrac{\lambdaT}{2}(J_{2,e},\diver v)_e\Bigr).
\end{aligned}
\end{equation}

The global efficiency estimate in Theorem~\ref{thm:efficiency-three-bc}
follows from the next three lemmas, which bound $\eta_M$, $\eta_q$,
and $\eta_A$ separately.

\begin{lemma}
\label{lem:M-eff-three-bc}
It holds that
\begin{equation}\label{eq:ap-three-73}
 \eta_M\lesssim\enorm{\sigma-\sigma_h}.
\end{equation}
\end{lemma}

\begin{proof}
On each triangle $K$, define $\Psi_M|_K\in P_{k+4}(K;\R^2)$ by
\begin{equation}\label{eq:ap-M-high-potential-dofs}
\begin{aligned}
D^\alpha\Psi_M(a)&=0 &&(|\alpha|\le1),\\
(\Psi_M,p)_e&=
\begin{cases}
 \displaystyle\min\left\{h_e,\frac{h_e^3}{\lambdaT}\right\}
 (J_{1,e},p\cdot n_e)_e,
 &e\in\mathcal E_h^i\cup\mathcal E_h^{HC},\\
 0,&e\subset\Gamma_{HSS}\cup\Gamma_F,
\end{cases}
&&p\in P_k(e;\R^2),\\
(\diver\Psi_M,q)_e&=0
&&q\in P_{k+1}(e),\\
(\Psi_M,r)_K&=-\min\left\{h_K^2,\frac{h_K^4}{\lambdaT}\right\}
(R_{K},r)_K
&&r\in\RT_{k-1}^\perp(K).
\end{aligned}
\end{equation}
Unisolvence follows from
\cite[(3.25)--(3.28)]{HuMaZhangAdaptive}.
Moreover, $\Psi_M\in V_\Gamma$ and
$\symcurl\Psi_M\in\Sig\cap\ker(\dDiv)$.

Taking $v=\Psi_M$ in \eqref{eq:ap-vector-residual} leaves only
the terms involving $R_{K}$ and $J_{1,e}$. Since $A$ is constant,
$R_{K}\in P_{k-1}(K;\R^2)\subset\RT_{k-1}^\perp(K)$
and $J_{1,e}n_e\in P_k(e;\R^2)$. 
With $r=R_{K}$ and $p=J_{1,e}n_e$,
\eqref{eq:ap-M-high-potential-dofs} and
\eqref{eq:continuous-two-field} give
\[
 \eta_M^2=-a_t(\sigma_h,\symcurl\Psi_M)
         =a_t(\sigma-\sigma_h,\symcurl\Psi_M).
\]
Scaling arguments show
\[
\begin{aligned}
 \enorm{\symcurl\Psi_M}^2
 \lesssim{}&
 \sum_{K\in\mathcal{T}_h}\left(h_K^{-2}+\lambdaT h_K^{-4}\right)
 \min\left\{h_K^2,\frac{h_K^4}{\lambdaT}\right\}^{\!2}
 \|R_{K}\|_{0,K}^2\\
 &+\sum_{e\in\mathcal E_h^i\cup\mathcal E_h^{HC}}
 \left(h_e^{-1}+\lambdaT h_e^{-3}\right)
 \min\left\{h_e,\frac{h_e^3}{\lambdaT}\right\}^{\!2}
 \|J_{1,e}\|_{0,e}^2.
\end{aligned}
\]
The inequality $(a^{-1}+b^{-1})\min\{a,b\}^2\le 2\min\{a,b\}$
for $a,b>0$, together with \eqref{eq:ap-three-56}, yields
$\enorm{\symcurl\Psi_M}\lesssim\eta_M$. This shows
\[
 \eta_M^2
 \le\enorm{\sigma-\sigma_h}\,
     \enorm{\symcurl\Psi_M}
 \lesssim\enorm{\sigma-\sigma_h}\,\eta_M 
\]
and concludes the proof.
\end{proof}

\begin{lemma}
\label{lem:q-edge-lifting-three-bc}
It holds that
\begin{equation}\label{eq:ap-three-77}
 \eta_q\lesssim\enorm{\sigma-\sigma_h}.
\end{equation}
\end{lemma}

\begin{proof}
For $e\in\mathcal E_h^i\cup\mathcal E_h^{HC}\cup\mathcal E_h^{HSS}$,
set $\delta_e:=\min\{h_e,\sqrt{\lambdaT}\}$. Define $\Psi_e\in V_\Gamma$ by
\eqref{eq:ap-q-lifting-formula}.
Both $\Psi_e$ and $\diver\Psi_e$ vanish on the other edges, and
\begin{equation}\label{eq:ap-q-lifting-trace}
 \Psi_e|_e=0,\qquad
 \diver\Psi_e|_e=2\delta_e\beta_e J_{2,e},
\end{equation}
where $(\beta_e J_{2,e},J_{2,e})_e\simeq\|J_{2,e}\|_{0,e}^2$.
The function $\Psi_e$ is supported in the triangles adjacent to $e$ and satisfies
\begin{equation}\label{eq:ap-q-lifting-scaling}
 \|\Psi_e\|_0+\delta_e|\Psi_e|_1+\delta_e^2|\diver\Psi_e|_1
 \lesssim\delta_e^{5/2}\|J_{2,e}\|_{0,e}.
\end{equation}
Hence
\begin{equation}\label{eq:ap-three-79}
 \enorm{\symcurl\Psi_e}
 \lesssim
 \min\{\lambdaT h_e,\lambdaT^{3/2}\}^{1/2}
 \|J_{2,e}\|_{0,e}.
\end{equation}

Define
\[
 \Psi_q:=
 \sum_{e\in\mathcal E_h^i\cup\mathcal E_h^{HC}
                  \cup\mathcal E_h^{HSS}}\Psi_e.
\]
Finite overlap ensures that $\enorm{\symcurl\Psi_q}\lesssim\eta_q$.
For each $K$ adjacent to $e$, the shape regularity implies
$\delta_e^4\lesssim\lambdaT\min\{h_K^2,h_K^4/\lambdaT\}$.
Consequently,
\[
 \sum_{K\in\mathcal{T}_h}
 \min\left\{h_K^2,\frac{h_K^4}{\lambdaT}\right\}^{-1}
 \|\Psi_q\|_{0,K}^2
 \lesssim\eta_q^2.
\]

Since $\Psi_q$ vanishes on every edge, the edge sums in
\eqref{eq:ap-vector-residual} reduce to the terms involving $J_{2,e}$.
The element terms involving $R_{K}$ remain.
The trace identity \eqref{eq:ap-q-lifting-trace} and the weighted
norm equivalence on each edge give
\[
 \displaystyle\frac{\lambdaT}{2}\sum_{e\in\Ehi\cup\mathcal E_h^{HC}\cup\mathcal E_h^{HSS}}(J_{2,e},\diver\Psi_q)_e
 =\sum_{e\in\Ehi\cup\mathcal E_h^{HC}\cup\mathcal E_h^{HSS}}\lambdaT\delta_e(\beta_e J_{2,e},J_{2,e})_e
 \simeq\eta_q^2.
\] Testing
\eqref{eq:continuous-two-field} with $\symcurl\Psi_q$ therefore gives
\[
 \eta_q^2
 \lesssim
 \left|a_t(\sigma-\sigma_h,\symcurl\Psi_q)\right|
 +\left|\sum_{K\in\mathcal{T}_h}(R_{K},\Psi_q)_K\right|.
\]
The first term is bounded by $C\enorm{\sigma-\sigma_h}\,\eta_q$.
For the second term, by the Cauchy--Schwarz inequality with the cell
weights from \eqref{eq:ap-three-56},
\[
\begin{aligned}
 \left|\sum_{K\in\mathcal{T}_h}(R_{K},\Psi_q)_K\right|
 &\le
 \left(\sum_K\min\left\{h_K^2,\frac{h_K^4}{\lambdaT}\right\}
 \|R_{K}\|_{0,K}^2\right)^{1/2}
 \left(\sum_K\min\left\{h_K^2,\frac{h_K^4}{\lambdaT}\right\}^{-1}
 \|\Psi_q\|_{0,K}^2\right)^{1/2}\\
 &\lesssim\eta_M\eta_q.
\end{aligned}
\]
Consequently, $\eta_q\lesssim\enorm{\sigma-\sigma_h}+\eta_M$. This and 
Lemma~\ref{lem:M-eff-three-bc} prove  \eqref{eq:ap-three-77}.
\end{proof}

\begin{lemma}
\label{lem:airy-efficiency}
It holds that
\begin{equation}\label{eq:ap-airy-efficiency}
 \eta_A\lesssim\|\sigma-\sigma_h\|_0
 \lesssim\enorm{\sigma-\sigma_h}.
\end{equation}
\end{lemma}

\begin{proof}
Define a piecewise $P_{k+5}$ function $\psi$ by prescribing, on each
$K\in\Th$,
\begin{equation}\label{eq:ap-airy-global-dofs}
\begin{aligned}
(\psi_K,p)_K&=\min\{h_K^4,\lambdaT h_K^2\}
                  (\rot R_{K},p)_K
&&p\in P_{k-1}(K),\\
(\psi_K,p)_e&=
\begin{cases}
 \min\{h_e^3,\lambdaT h_e\}(J_{3,e},p)_e,
 &e\in\mathcal E_h^i\cup\mathcal E_h^{HC},\\
 0,&e\subset\Gamma_{HSS}\cup\Gamma_F,
\end{cases}
&&p\in P_{k-1}(e),\\
(\partial_{n_e}\psi_K,p)_e&=
\begin{cases}
 (h_eJ_{4,e},p)_e,
 &e\in\mathcal E_h^i\cup\mathcal E_h^{HC}\cup\mathcal E_h^{HSS},\\
 0,&e\subset\Gamma_F,
\end{cases}
&&p\in P_k(e),\\
D^\alpha\psi_K(a)&=0&&(|\alpha|\le2).
\end{aligned}
\end{equation}
Local unisolvence and scaling arguments, as in
\cite{ChenHuHuangMan2018}, give
\[
\begin{aligned}
 \|\psi\|_{0,K}^2
 &\lesssim
   \min\{h_K^4,\lambdaT h_K^2\}^2\|\rot R_{K}\|_{0,K}^2+\sum_{e\in\E(K)\cap(\Ehi\cup\mathcal E_h^{HC})}
  h_e\min\{h_e^3,\lambdaT h_e\}^2\|J_{3,e}\|_{0,e}^2\\
 &\quad+\sum_{e\in\E(K)\cap(\Ehi\cup\mathcal E_h^{HC}
                                   \cup\mathcal E_h^{HSS})}
  h_e^5\|J_{4,e}\|_{0,e}^2.
\end{aligned}
\]
The boundary data give $\psi=0$ on $\Gamma_{HSS}\cup\Gamma_F$
and $\partial_n\psi=0$ on $\Gamma_F$. Hence $\psi\in W_\Gamma^A$.

The first two weights in \eqref{eq:ap-three-58} are bounded above by
$h_K^4$ and $h_e^3$, respectively. The inverse inequality and shape
regularity therefore give
\[
 |\psi|_2^2\lesssim\sum_{K\in\mathcal{T}_h}h_K^{-4}\|\psi\|_{0,K}^2
 \lesssim\eta_A^2.
\]
Since $\psi$ vanishes at every vertex, the choice of  $z=\psi$ in \eqref{eq:ap-airy-residual} and \eqref{eq:ap-airy-global-dofs} lead to
\[
 (A\sigma_h,\symcurl\curl\psi)=\eta_A^2.
\]
Moreover, $\curl\psi\in V_\Gamma$ and
$\Div(\symcurl\curl\psi)=0$. Testing
\eqref{eq:continuous-two-field} with $\symcurl\curl\psi$ gives
$(A\sigma,\symcurl\curl\psi)=0$. Consequently,
\[
\begin{aligned}
 \eta_A^2
 &= (A(\sigma_h-\sigma),\symcurl\curl\psi)\lesssim \|\sigma-\sigma_h\|_0|\psi|_2
 \lesssim \|\sigma-\sigma_h\|_0\eta_A.
\end{aligned}
\]
This concludes the proof.
\end{proof}

\begin{theorem}[Lower bound]
\label{thm:efficiency-three-bc}
There holds
\begin{equation*}
 \eta_M+\eta_q+\eta_A\lesssim\enorm{\sigma-\sigma_h},
 \qquad
 \eta\lesssim\enorm{\sigma-\sigma_h}+\osc_t(g).
\end{equation*}
\end{theorem}

\begin{proof}
Lemmas~\ref{lem:M-eff-three-bc},
\ref{lem:q-edge-lifting-three-bc}, and~\ref{lem:airy-efficiency}
show  the first bound. The definition of $\eta$ in
\eqref{eq:ap-three-55} provides the second.
\end{proof}

\section{Numerical experiments}\label{sec:numerics}

Three numerical examples are presented for the lowest-order case $k=3$ in \eqref{eq:discrete-two-field}.
The first example verifies the a priori convergence rates for a smooth solution.  The
second one illustrates the adaptive algorithm driven by the residual estimator in Section \ref{sec:aposteriori} under
mixed HC/F boundary conditions.  The third one examines the thin-plate behavior
near a free boundary and compares strong-trace and Nitsche treatments. Unless otherwise stated,
the material constants satisfy
\[
 \mu=\frac{E}{2(1+\nu)},
 \qquad
 D=\frac{E}{12(1-\nu^2)}.
\]

\subsection{\texorpdfstring{Smooth solution and uniform refinement}{Smooth solution and uniform refinements}}

Let $\Omega=(0,1)^2$ and take $E=1$, $\nu=0.3$, and $k_s=5/6$.
Following \cite[Section~5]{HuYang2025}, let
$f_0(a)=a(a-1)$, $f_1(a)=5a^2-5a+1$, and $f_2(a)=2a-1$.
The exact deflection and rotation used here are
\[
\begin{aligned}
 w(x,y)
 ={}&\frac{100}{3}f_0(x)^3f_0(y)^3-\frac{200t^2}{5(1-\nu)}
 \left[
 f_0(y)^3f_0(x)f_1(x)
 +f_0(x)^3f_0(y)f_1(y)
 \right],
\end{aligned}
\]
and
\[
 \phi(x,y)
 =100
 \begin{pmatrix}
 f_0(y)^3f_0(x)^2f_2(x)\\
 f_0(x)^3f_0(y)^2f_2(y)
 \end{pmatrix}.
\]
Let $\sigma=D[(1-\nu)\symgrad(\phi)+\nu\diver\phi\,I]$ and
$g=\dDiv\sigma$.
Since $w=0$ and $\phi=0$ on $\partial\Omega$, the boundary condition is
homogeneous HC.  
Starting from the two-triangle partition of the square, four uniform
refinements are performed and the discrete solutions are computed for
$t=1$, $t=10^{-2}$, and $t=10^{-4}$.

\begin{table}[htbp]
\centering
\caption{Errors and convergence rates for the smooth solution.}
\label{tab:smooth-convergence}
\small
\setlength{\tabcolsep}{3.2pt}
\begin{tabular}{rrrrrrr}
\toprule
$h$
& $\enorm{\sigma-\sigma_h}$ & rate
& $\norm{\sigma-\sigma_h}_0$ & rate
& $\norm{w-w_h}_0$ & rate\\
\midrule
\multicolumn{7}{c}{$t=1$}\\
\midrule
$1$ & $2.312\mathrm{E}{-1}$ & -- & $1.627\mathrm{E}{-2}$ & -- & $5.935\mathrm{E}{-2}$ & -- \\
$1/2$ & $8.726\mathrm{E}{-2}$ & $1.41$ & $4.852\mathrm{E}{-3}$ & $1.75$ & $2.243\mathrm{E}{-2}$ & $1.40$ \\
$1/4$ & $1.363\mathrm{E}{-2}$ & $2.68$ & $4.533\mathrm{E}{-4}$ & $3.42$ & $7.427\mathrm{E}{-3}$ & $1.59$ \\
$1/8$ & $1.903\mathrm{E}{-3}$ & $2.84$ & $3.474\mathrm{E}{-5}$ & $3.71$ & $2.061\mathrm{E}{-3}$ & $1.85$ \\
$1/16$ & $2.487\mathrm{E}{-4}$ & $2.94$ & $2.316\mathrm{E}{-6}$ & $3.91$ & $5.291\mathrm{E}{-4}$ & $1.96$ \\
\midrule
\multicolumn{7}{c}{$t=10^{-2}$}\\
\midrule
$1$ & $5.282\mathrm{E}{-2}$ & -- & $1.621\mathrm{E}{-2}$ & -- & $4.043\mathrm{E}{-3}$ & -- \\
$1/2$ & $1.411\mathrm{E}{-2}$ & $1.90$ & $4.499\mathrm{E}{-3}$ & $1.85$ & $1.021\mathrm{E}{-3}$ & $1.99$ \\
$1/4$ & $1.323\mathrm{E}{-3}$ & $3.42$ & $4.110\mathrm{E}{-4}$ & $3.45$ & $2.324\mathrm{E}{-4}$ & $2.14$ \\
$1/8$ & $1.025\mathrm{E}{-4}$ & $3.69$ & $3.116\mathrm{E}{-5}$ & $3.72$ & $5.676\mathrm{E}{-5}$ & $2.03$ \\
$1/16$ & $7.185\mathrm{E}{-6}$ & $3.83$ & $2.073\mathrm{E}{-6}$ & $3.91$ & $1.432\mathrm{E}{-5}$ & $1.99$ \\
\midrule
\multicolumn{7}{c}{$t=10^{-4}$}\\
\midrule
$1$ & $5.278\mathrm{E}{-2}$ & -- & $1.621\mathrm{E}{-2}$ & -- & $4.038\mathrm{E}{-3}$ & -- \\
$1/2$ & $1.408\mathrm{E}{-2}$ & $1.91$ & $4.499\mathrm{E}{-3}$ & $1.85$ & $1.019\mathrm{E}{-3}$ & $1.99$ \\
$1/4$ & $1.315\mathrm{E}{-3}$ & $3.42$ & $4.110\mathrm{E}{-4}$ & $3.45$ & $2.318\mathrm{E}{-4}$ & $2.14$ \\
$1/8$ & $1.004\mathrm{E}{-4}$ & $3.71$ & $3.115\mathrm{E}{-5}$ & $3.72$ & $5.660\mathrm{E}{-5}$ & $2.03$ \\
$1/16$ & $6.688\mathrm{E}{-6}$ & $3.91$ & $2.070\mathrm{E}{-6}$ & $3.91$ & $1.428\mathrm{E}{-5}$ & $1.99$ \\
\bottomrule
\end{tabular}
\end{table}

Table~\ref{tab:smooth-convergence} reports the errors
$\enorm{\sigma-\sigma_h}$, $\norm{\sigma-\sigma_h}_0$, and
$\norm{w-w_h}_0$, together with their convergence rates, for thicknesses
$t=1,10^{-2},10^{-4}$. The observed rates do not degenerate as $t$ decreases
and coincide with those in Theorems~\ref{thm:at-error}
and~\ref{thm:L2-error}.

\subsection{\texorpdfstring{Adaptive refinement with mixed HC/F boundary conditions}{Adaptive refinement with mixed HC/F boundary conditions}}

Following \cite[Section~4.2]{GallistlSchedensack2025}, take
$\Omega=(-1,1)^2\setminus([0,1]\times[-1,0])$ and
$\Gamma_{HC}=(\{0\}\times[-1,0])\cup([0,1]\times\{0\})$, with
$\Gamma_F=\partial\Omega\setminus\Gamma_{HC}$.  Thus $w=0$ and $\phi=0$
on $\Gamma_{HC}$, while $\sigma n=0$ and $(\Div\sigma)\cdot n=0$ on
$\Gamma_F$.
The load is the piecewise constant function
\[
 g(x,y)=
 \begin{cases}
 -16,&(x,y)\in(-3/4,-1/2)^2,\\
 0,&\text{otherwise},
 \end{cases}
\]
with $E=1000$, $\nu=0.3$, and $k_s=5/6$.

For $t=1$ and $t=10^{-2}$, the initial mesh consists of 96 uniform triangles. It resolves the jumps in $g$, so
$\osc_t(g)=0$ throughout.
The adaptive algorithm employs the residual error estimator in
\eqref{eq:ap-three-55}, D\"orfler marking with $\theta=0.4$,
and the newest vertex bisection to generate refined meshes.

\begin{figure}[ht!]
\centering
\IfFileExists{numerics/adaptive_estimator_history_42.pdf}{%
  \includegraphics[width=\textwidth]{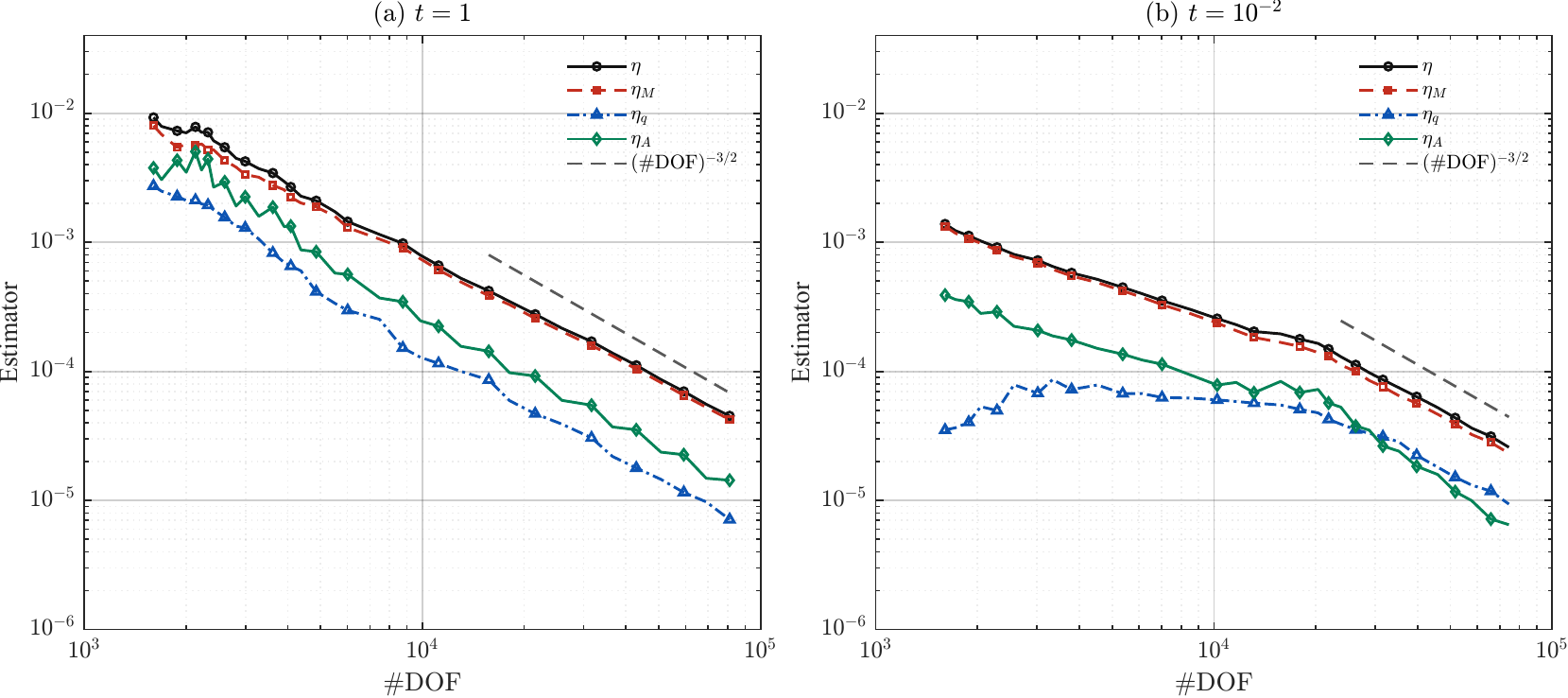}%
}{%
  \fbox{\parbox[c][15mm][c]{0.85\textwidth}{\centering\small\sffamily
    Figure file unavailable in this preview.\\[3pt]
    \texttt{\detokenize{numerics/adaptive_estimator_history_42.pdf}}}}%
}
\caption{The estimator $\eta$ and its components
$\eta_M$, $\eta_q$, and $\eta_A$ versus $N$ for the HC/F problem.}
\label{fig:adaptive-estimator-history}
\end{figure}

Figure~\ref{fig:adaptive-estimator-history} displays the estimator
$\eta$ and its components against the number of degrees of freedom $N$.
For both thicknesses, $\eta$ decays algebraically with $N$.
For $t=10^{-2}$, the slow initial decay of $\eta_q$ may be
attributed to the boundary layer in the shear force $q$
along the free boundary $\Gamma_F$ \cite{ArnoldFalk1996}.
As the mesh is refined, the decay rate of $\eta_q$ approaches
$N^{-3/2}$.

\begin{figure}[ht!]
\centering
\IfFileExists{numerics/adaptive_final_meshes_42.pdf}{%
  \includegraphics[width=0.92\textwidth]{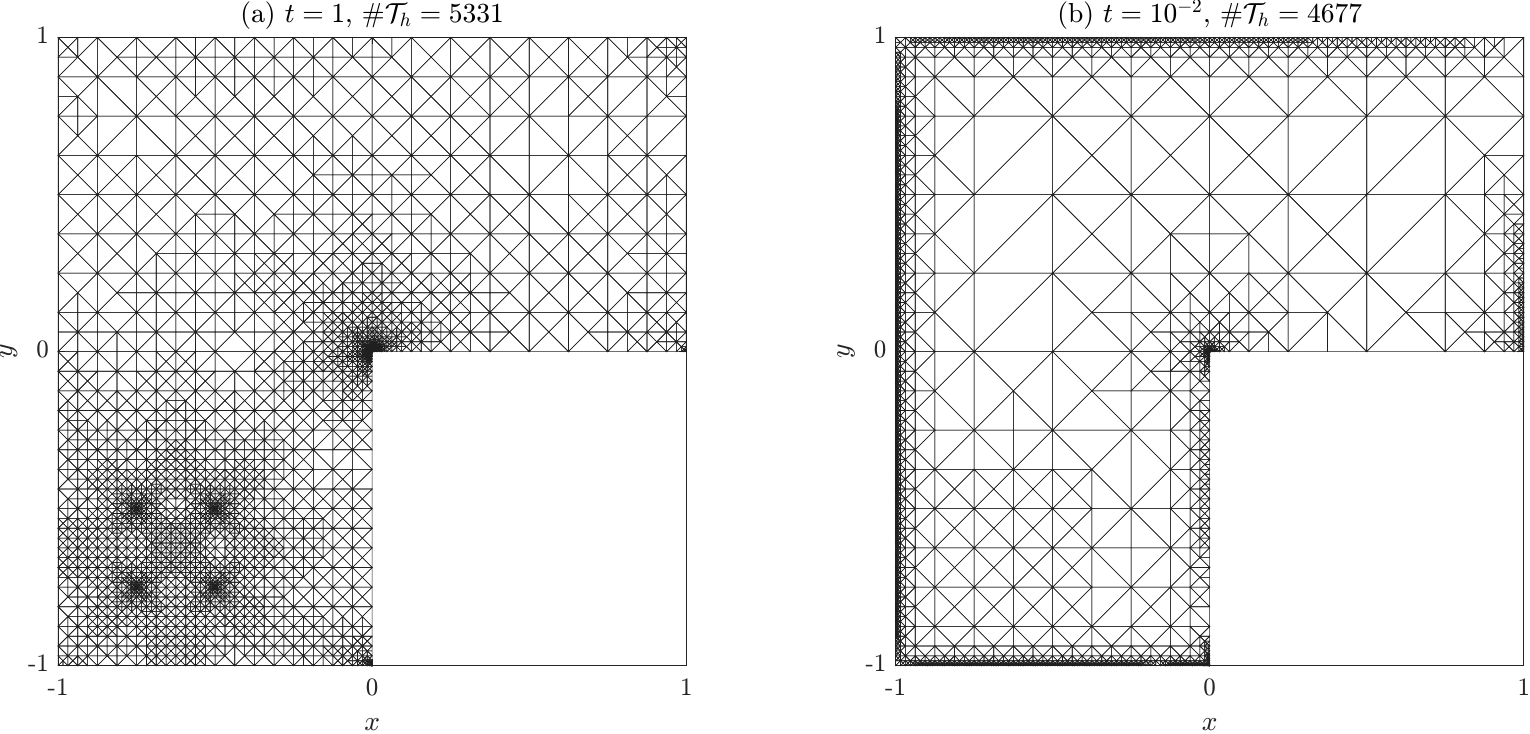}%
}{%
  \fbox{\parbox[c][15mm][c]{0.85\textwidth}{\centering\small\sffamily
    Figure file unavailable in this preview.\\[3pt]
    \texttt{\detokenize{numerics/adaptive_final_meshes_42.pdf}}}}%
}
\caption{Final adaptive meshes for the HC/F problem
with $t=1$ (left) and $t=10^{-2}$ (right).}
\label{fig:adaptive-final-meshes}
\end{figure}

For $t=1$, Figure~\ref{fig:adaptive-final-meshes} shows refinement
near the four corners of the square $(-3/4,-1/2)^2$ on which the load
acts and at the reentrant corner $(0,0)$. For both thicknesses, the
elements at $(0,0)$ are smaller than those at the other corners of
$\Omega$. This agrees with the corner singularity analysis of
R\"ossle and S\"andig~\cite{RoessleSaendig2011}. According to the corner singularity analysis in
\cite{RoessleSaendig2011}, the bending moment $\sigma$ belongs
locally to $H^{s-\epsilon}$ for any sufficiently small
$\epsilon>0$, where, for $\nu=0.3$, $s\approx0.604$ at the
reentrant corner $(0,0)$ and $s\approx0.758$ at the two HC/F
junctions $(0,-1)$ and $(1,0)$
\cite[Section~4.2]{GallistlSchedensack2025}.
At the remaining three corners, $\sigma$ belongs locally to $H^1$.  
For $t=10^{-2}$, refinement away from $(0,0)$ is concentrated along
the free boundary $\Gamma_F$, where the shear force develops a
boundary layer \cite{ArnoldFalk1996}.

\begingroup
\setlength{\intextsep}{7pt plus 1pt minus 1pt}
\setlength{\textfloatsep}{8pt plus 1pt minus 2pt}
\setlength{\floatsep}{7pt plus 1pt minus 1pt}
\makeatletter
\setlength{\@fptop}{0pt}
\setlength{\@fpsep}{10pt}
\setlength{\@fpbot}{0pt plus 1fil}
\makeatother
\FloatBarrier
\subsection{\texorpdfstring{Free-boundary behavior in the thin-plate regime}{Free-boundary behavior in the thin-plate regime}}
\label{sec:thin-limit-numerics}

The space $\Sigh$ in \eqref{eq:Sigma-h-defined} imposes
$\tau_{nn}=\tau_{sn}=(\Div\tau)\cdot n=0$ on $\Gamma_F$.
Since the Kirchhoff--Love plate need not satisfy $\tau_{sn}=0$, Nitsche's method   modifies only the free boundary conditions
in \eqref{eq:Sigma-h-defined}. Write $(\tau_h)_{sn}=s^T\tau_h n$.
On each free edge, impose
$
 n^T\tau_h n=0$ and $
 (\Div\tau_h)\cdot n+\partial_s(\tau_h)_{sn}=0.
$
At each corner $c$ shared by two free edges, let $e_1$ end at $c$
and $e_2$ start at $c$ in the orientation given by $s_e$. The
corner condition is
\[
 \jump{(\tau_h)_{sn}}_c
 :=s_{e_1}^T\tau_h(c)n_{e_1}-s_{e_2}^T\tau_h(c)n_{e_2}=0.
\]

For a smooth solution and any test tensor $\tau_h$ in the modified
space, integration by parts over $\Omega$ and along the free edges
in \eqref{eq:first-order-system} gives
\[
 a_t(\sigma,\tau_h)+b(\tau_h,w)
 =(\phi\cdot s-\partial_s w,(\tau_h)_{sn})_{\Gamma_F}
 =\lambdaT\bigl((\Div\sigma)\cdot s,(\tau_h)_{sn}\bigr)_{\Gamma_F}.
\]
To impose $\sigma_{sn}=0$ weakly, replace $a_t$ in
\eqref{eq:discrete-two-field} by the symmetric Nitsche form
\cite{Nitsche1971,GustafssonStenbergVideman2021}
\begin{equation}\label{eq:nitsche-free-form}
\begin{aligned}
 a_{t,h}^N(\sigma,\tau)
 ={}&a_t(\sigma,\tau)
 -\lambdaT\bigl((\Div\sigma)\cdot s,\tau_{sn}\bigr)_{\Gamma_F}
 -\lambdaT\bigl((\Div\tau)\cdot s,\sigma_{sn}\bigr)_{\Gamma_F}\\
 &+10(k+1)^2\lambdaT
 \sum_{e\in\mathcal E_h^F}h_e^{-1}(\sigma_{sn},\tau_{sn})_e .
\end{aligned}
\end{equation}
The penalty parameter scales quadratically with the polynomial degree $k$,
as in   \cite{LehrenfeldReusken2018}.
At $t=0$ all three boundary terms vanish, and the method reduces
to the Kirchhoff--Love discretization.

For smooth traction-free plates, the rotation estimate in
\cite[Section~6]{ArnoldFalk1996} implies
$\|\sigma-\sigma_0\|_0=O(t^{1/2})$. This motivates the use of the
Kirchhoff--Love solution as a reference for small $t$.
The numerical experiment uses $\Omega=(0,1)^2$ with HC on $x=0$,
HSS on $y=0,1$, and F on $x=1$. For $E=12$, $\nu=0$, and $k_s=5/6$,
the compliance operator $A$ is the identity and $\lambdaT=t^2/5$.
The load $g=\Delta^2w_0$ corresponds to the Kirchhoff--Love solution
\[
 w_0(x,y)=\left(\frac{6+2\pi^2}{1+\pi^2}x^2
 -\frac{8\pi^2+12}{3(1+\pi^2)}x^3+x^4\right)\sin(\pi y),
 \qquad \sigma_0=\Grad^2 w_0.
\]
In particular, $(\sigma_0)_{sn}(1,y)=4\pi\cos(\pi y)/(1+\pi^2)$. 
Table~\ref{tab:thin-limit} reports the $L^2$ errors and convergence
rates on uniform meshes for $t=10^{-4}$ and $t=10^{-6}$. 
These errors include the difference
between the Reissner--Mindlin and Kirchhoff--Love solutions. For both thicknesses, the bending moment error of the strong-trace
formulation decays at a rate approaching $1/2$. For both thicknesses, Nitsche's method yields a smaller bending moment error relative to the Kirchhoff–Love solution than the strong-trace formulation. Both methods give deflection errors of
approximately second order.

\begin{table}[htbp]
\centering
\caption{Errors and convergence rates relative to the
Kirchhoff--Love solution.}
\label{tab:thin-limit}
\small
\setlength{\tabcolsep}{3pt}
\begin{tabular*}{\linewidth}{@{\extracolsep{\fill}}rrrrrrrrr@{}}
\toprule
 & \multicolumn{4}{c}{$t=10^{-4}$}
 & \multicolumn{4}{c}{$t=10^{-6}$}\\
\cmidrule(lr){2-5}\cmidrule(l){6-9}
$h$ & $\norm{\sigma_0-\sigma_h}_0$ & rate & $\norm{w_0-w_h}_0$ & rate
    & $\norm{\sigma_0-\sigma_h}_0$ & rate & $\norm{w_0-w_h}_0$ & rate\\
\midrule
\multicolumn{9}{c}{Strong-trace formulation}\\
\(1/2\) & \(2.4453\mathrm{E}{-1}\) & -- & \(2.3446\mathrm{E}{-2}\) & -- & \(2.4453\mathrm{E}{-1}\) & -- & \(2.3446\mathrm{E}{-2}\) & --\\
\(1/4\) & \(1.5334\mathrm{E}{-1}\) & 0.673 & \(6.2056\mathrm{E}{-3}\) & 1.918 & \(1.5334\mathrm{E}{-1}\) & 0.673 & \(6.2056\mathrm{E}{-3}\) & 1.918\\
\(1/8\) & \(1.0514\mathrm{E}{-1}\) & 0.544 & \(1.6131\mathrm{E}{-3}\) & 1.944 & \(1.0514\mathrm{E}{-1}\) & 0.544 & \(1.6131\mathrm{E}{-3}\) & 1.944\\
\(1/16\) & \(7.3576\mathrm{E}{-2}\) & 0.515 & \(4.3963\mathrm{E}{-4}\) & 1.875 & \(7.3576\mathrm{E}{-2}\) & 0.515 & \(4.3963\mathrm{E}{-4}\) & 1.875\\
\midrule
\multicolumn{9}{c}{Nitsche formulation}\\
\(1/2\) & \(5.3853\mathrm{E}{-2}\) & -- & \(2.3504\mathrm{E}{-2}\) & -- & \(5.3853\mathrm{E}{-2}\) & -- & \(2.3504\mathrm{E}{-2}\) & --\\
\(1/4\) & \(3.8845\mathrm{E}{-3}\) & 3.793 & \(6.1601\mathrm{E}{-3}\) & 1.932 & \(3.8845\mathrm{E}{-3}\) & 3.793 & \(6.1601\mathrm{E}{-3}\) & 1.932\\
\(1/8\) & \(2.5307\mathrm{E}{-4}\) & 3.940 & \(1.5628\mathrm{E}{-3}\) & 1.979 & \(2.5259\mathrm{E}{-4}\) & 3.943 & \(1.5628\mathrm{E}{-3}\) & 1.979\\
\(1/16\) & \(4.7248\mathrm{E}{-5}\) & 2.421 & \(3.9220\mathrm{E}{-4}\) & 1.994 & \(1.5968\mathrm{E}{-5}\) & 3.984 & \(3.9220\mathrm{E}{-4}\) & 1.994\\
\bottomrule
\end{tabular*}
\end{table}

\FloatBarrier
\endgroup

\section*{Declaration of AI Use}

GPT 6.2 Astra was used to assist with the literature review, language
editing, and coding for the numerical experiments. It also assisted in
constructing the thickness-dependent edge lifting function in
Appendix~\ref{app:q-edge-lifting}. The authors subsequently checked the
construction and verified its proof. The authors take full responsibility
for the content of this paper.

\IfFileExists{abbrvurl-nodoi.bst}
  {\bibliographystyle{abbrvurl-nodoi}}
  {\bibliographystyle{abbrv}}
\bibliography{mindlin_references_44_nitsche}

\clearpage
\appendix
\section{A thickness-dependent edge lifting}
\label{app:q-edge-lifting}

Let $e\in\mathcal E_h^i\cup\mathcal E_h^{HC}\cup\mathcal E_h^{HSS}$
and $\delta_e=\min\{h_e,\sqrt{\lambdaT}\}$. Let $s$ denote arclength
along $e$ in the direction $s_e$ and $r$ the signed distance from $e$,
positive in the direction $n_e$.
Choose a nonnegative, nonzero $\beta\in C_c^\infty(1/4,3/4)$ and set
$\beta_e(s)=\beta(s/h_e)$. Consider the strip
\[
 \frac{h_e}{4}<s<\frac{3h_e}{4},\qquad
 r\in
 \begin{cases}
  (-c\delta_e,c\delta_e), & e\in\mathcal E_h^i,\\
  (-c\delta_e,0], & e\in\mathcal E_h^{HC}\cup\mathcal E_h^{HSS}.
 \end{cases}
\]
By shape regularity,
$c>0$ can be chosen independently of $e$ so that the strip lies in
the union of the elements having $e$ as an edge.
Choose $\chi\in C_c^\infty(-c,c)$ with $\chi(0)=1$ and define
$\Psi_e$ on the strip by
\begin{equation}\label{eq:ap-q-lifting-formula}
 \Psi_e(s,r)=2\delta_e\,\beta_e(s)J_{2,e}(s)\,r\chi(r/\delta_e)n_e
\end{equation}
and extend $\Psi_e$ by zero in the rest of $\Omega$.
Since $\chi(0)=1$,
\[
 \Psi_e|_e=0,\qquad
 (\diver\Psi_e)|_e
 =\left.\partial_r(\Psi_e\cdot n_e)\right|_{r=0}
 =2\delta_e\beta_e J_{2,e}.
\]
This proves \eqref{eq:ap-q-lifting-trace} with the same traces on both
sides of an interior edge. The support
of $\Psi_e$ is disjoint from all other mesh edges. Thus $\Psi_e$ has
zero normal trace on $\Gamma_{HSS}$, and both $\Psi_e$ and $\diver\Psi_e$
vanish on $\Gamma_F$, so $\Psi_e\in V_\Gamma$.
Since $J_{2,e}\in P_{k-1}(e)$ and $\beta$ is positive on an open
subinterval, norm equivalence on the reference edge gives
$(\beta_e J_{2,e},J_{2,e})_e\simeq\|J_{2,e}\|_{0,e}^2$.

The product rule, $h_e\|\partial_s\beta_e\|_{L^\infty(e)}\lesssim1$,
and the polynomial inverse inequality for $J_{2,e}$ give
\[
 \|\beta_e J_{2,e}\|_{0,e}
 +h_e\|\partial_s(\beta_e J_{2,e})\|_{0,e}
 \lesssim\|J_{2,e}\|_{0,e}.
\]
For $j=0,1,2$, the change of variables $\xi=r/\delta_e$ gives
\[
 \|\partial_r^j(r\chi(r/\delta_e))\|_{L^2(-c\delta_e,c\delta_e)}
 =\delta_e^{3/2-j}\|\partial_\xi^j(\xi\chi(\xi))\|_{L^2(-c,c)}
 \lesssim\delta_e^{3/2-j}.
\]
Applying these estimates to \eqref{eq:ap-q-lifting-formula} and using
$\delta_e\le h_e$ yields \eqref{eq:ap-q-lifting-scaling}.

\section{Boundary-preserving commuting interpolations}
\label{app:boundary-interpolation}

\begin{proof}[Proof of Lemma~\ref{lem:boundary-commuting}]
The construction of $\IhV$ starts with the scalar interpolation 
$S_h^\Gamma$.
For each vertex $a$ and edge $e$, choose $K_a,K_e\in\Th$ with
$a\in\V(K_a)$ and $e\in\E(K_e)$. Let $\mathsf P_j^K$ denote the
componentwise $L^2(K)$ projection onto $P_j(K)$.

For $\zeta\in H^1(\Omega)$ with $\zeta=0$ on $\Gamma_F$, define
$\zeta_h=S_h^\Gamma\zeta\in W_{h,\Gamma}^k$ by setting the vertex
values on $\overline{\Gamma_F}$ and the moments on free edges to
zero. The remaining degrees of freedom are given by
\begin{equation}\label{eq:boundary-scalar-interpolant}
\begin{aligned}
 \zeta_h(a)&=(\mathsf P_k^{K_a}\zeta)(a)
    && a\notin\overline{\Gamma_F},\\
 (\zeta_h,q)_e&=(\mathsf P_k^{K_e}\zeta,q)_e
    && e\not\subset\Gamma_F,\quad q\in P_{k-2}(e),\\
 (\zeta_h,q)_K&=(\zeta,q)_K
    && q\in P_{k-3}(K).
\end{aligned}
\end{equation}

For $v\in V_\Gamma$, the construction of $v_h=\IhV v$ relies on
the following degrees of freedom for $P_{k+1}(K;\R^2)$
\cite{HuMaZhang2021,HuMaZhangAdaptive}.
\begin{equation}\label{eq:boundary-potential-dofs}
\begin{aligned}
 v(a),\quad \nabla v(a)
    &\qquad a\in\V(K),\\
 (v,p)_e,\quad (\diver v,q)_e
    &\qquad p\in P_{k-3}(e;\R^2),\quad
    q\in P_{k-2}(e),\quad e\in\E(K),\\
 (v,r)_K &\qquad r\in\RT_{k-4}^\perp(K).
\end{aligned}
\end{equation}
At each vertex $a$, set $(\diver v_h)(a)=(S_h^\Gamma\diver v)(a)$.
Recall that $v\cdot n_e$ is constant on each HSS edge $e$.
For each boundary edge $e$ with endpoint $a$, impose in addition
\[
\begin{aligned}
 v_h(a)\cdot n_e&=(v\cdot n_e)|_e,\qquad
 n_e^T\nabla v_h(a)s_e=0
     && e\in\mathcal E_h^{HSS},\\
 v_h(a)&=0,\qquad \nabla v_h(a)s_e=0
     && e\in\mathcal E_h^F.
\end{aligned}
\]
Set the remaining independent components of $v_h(a)$ and
$\nabla v_h(a)$ equal to the corresponding components of
$(\mathsf P_{k+1}^{K_a}v)(a)$ and $(\mathsf P_k^{K_a}\nabla v)(a)$,
respectively. 
Two nonparallel HSS edges meeting at $a$ determine $v_h(a)$
uniquely. Since the trace of $v$ belongs to $H^{1/2}(\partial\Omega)$,
the normal components agree on adjacent collinear HSS edges
and vanish on an HSS edge meeting a free edge.
The gradient conditions are compatible since
$S_h^\Gamma(\diver v)=0$ on $\Gamma_F$.  For $p,q,r$ as in \eqref{eq:boundary-potential-dofs},
set
\begin{equation}\label{eq:boundary-vector-interpolant}
 (v_h,p)_e=(v,p)_e,\qquad
 (\diver v_h,q)_e=(S_h^\Gamma(\diver v),q)_e,\qquad
 (v_h,r)_K=(v,r)_K.
\end{equation}
The endpoint values, tangential derivatives, and edge moments
determine $v_h|_e$. Hence $v_h$ is continuous,
$v_h\cdot n=v\cdot n$ on $\Gamma_{HSS}$, and $v_h=0$ on
$\Gamma_F$. Similarly, $\diver v_h$ and $S_h^\Gamma(\diver v)$
agree on each edge.

For $q\in P_{k-3}(K)$, integration by parts and
\eqref{eq:boundary-vector-interpolant} show 
\[
 (\diver(v_h-v),q)_K
 =((v_h-v)\cdot n,q)_{\partial K}-(v_h-v,\nabla q)_K=0,
\]
since $\nabla q\in\RT_{k-4}^\perp(K)$. Taking $q=1$ gives
$(\diver(v-v_h),1)_K=0$. By \eqref{eq:boundary-scalar-interpolant},
\[
 (\diver v_h,q)_K=(\diver v,q)_K=(S_h^\Gamma(\diver v),q)_K
 \qquad\forall q\in P_{k-3}(K).
\]
The edge values and element moments determine a polynomial in $P_k(K)$
uniquely. Hence $\diver v_h=S_h^\Gamma(\diver v)$ and
$v_h\in V_{h,\Gamma}$.

Scaling the degrees of freedom in \eqref{eq:boundary-scalar-interpolant}
gives
\[
 \|\zeta_h\|_{0,K}\lesssim\|\zeta\|_{0,\omega(K)},\qquad
 \|S_h^\Gamma(\diver v)\|_{0,K}\lesssim |v|_{1,\omega(K)}.
\]
Scaling the vector degrees of freedom, with the trace inequality
for $v$ and the inverse inequality for $S_h^\Gamma(\diver v)$, gives
\[
 \|v_h\|_{0,K}\lesssim
 \|v\|_{0,\omega(K)}+h_K|v|_{1,\omega(K)}.
\]

The local interpolation formulas preserve constants on patches without
a free edge, while $\zeta$ and $v$ vanish on the free edges of the
remaining patches. The preceding stability estimates and the
Poincar\'e inequality then yield the error estimates in 
\eqref{eq:boundary-commuting-estimates} by a standard scaling argument.
\end{proof}
\end{document}